\documentclass[11pt,a4paper]{article}
\usepackage[margin=27mm]{geometry}
\usepackage[T1]{fontenc}
\usepackage{lmodern}
\usepackage{amsmath,amssymb,amsthm,microtype,bbm}
\usepackage[hidelinks]{hyperref}
\hypersetup{pdftitle={Quantitative Particle Approximation of Equilibrium for Density-Dependent Diffusions},pdfauthor={Denis Belomestny, Ekaterina Morozova},pdfsubject={McKean--Vlasov diffusions, Nemytskii coefficients, Interacting particle systems},pdfkeywords={density-dependent diffusion, radial potential, stationary density, shell particles, equilibrium approximation}}
\usepackage{enumitem}
\setlist[enumerate]{itemsep=2pt,topsep=5pt}
\newtheorem{assumption}{Assumption}
\newtheorem{theorem}{Theorem}[section]
\newtheorem{lemma}[theorem]{Lemma}
\newtheorem{proposition}[theorem]{Proposition}
\newtheorem{corollary}[theorem]{Corollary}
\theoremstyle{definition}

\theoremstyle{remark}
\newtheorem{remark}[theorem]{Remark}
\newcommand{\R}{\mathbb R}
\newcommand{\E}{\mathbb E}
\newcommand{\KL}{\operatorname{KL}}
\newcommand{\Ent}{\operatorname{Ent}}
\newcommand{\XiT}{\Xi_0}
\newcommand{\Clip}{\mathsf C_R}
\numberwithin{equation}{section}
\makeatletter
 \usepackage{authblk}
\title{Quantitative Particle Approximation of Equilibrium for Density-Dependent Diffusions}
\author[1]{Denis Belomestny\thanks{Email: denis.belomestny@uni-due.de}}
\author[1]{Ekaterina Morozova\thanks{Corresponding author. Email: ekaterina.morozova@uni-due.de}}

\affil[1]{Duisburg-Essen University, 
Essen, Germany}
\date{}
\begin{document}
\maketitle
\begin{abstract}
We study a quantitative particle approximation of the stationary law \(\pi\) of density-dependent diffusions with radial confinement. Our construction uses clipped polynomial approximations based on leave-one-out annular counts. Under suitable assumptions on the coefficients, we bound the R\'enyi divergence of the \(N\)-interacting particle law relative to \(\pi^{\otimes N}\), showing that the contribution of the initial discrepancy decays exponentially in time, while the sampling and reconstruction errors are uniformly bounded in time. For a \(\beta\)-H\"older density-dependent drift coefficient, balancing the latter two errors yields a relative entropy bound of order \(kN^{-2(\beta+1)/(2\beta+3)}\) for the \(k\)-particle marginal relative to \(\pi^{\otimes k}\). This bound holds uniformly in time for particles initialised independently from \(\pi\), providing a propagation of chaos result, and after \(O(\log N)\) time for general admissible product initial laws. The proof combines weighted exponential occupancy estimates with a logarithmic Sobolev inequality for the stationary law.

\end{abstract}

\section{Introduction}

Consider the McKean--Vlasov diffusion of the form
\begin{equation}\label{eq:model}
 dY_t=-\Xi_0(p_t(Y_t))\nabla\Psi(Y_t)dt+\sqrt2\,dW_t,
\end{equation}
where \(W\) is a standard Brownian motion in \(\R^d\), and \(p_t\) denotes the density of \(Y_t\). The function 
\(\Psi(x)=\psi(|x|^2)\) is a confining potential which is assumed to be radial, and \(\Xi_0\) is a positive function, bounded below and above. Diffusions with coefficients depending on their law originate from the work of McKean~\cite{McKean1966}, who gave a probabilistic interpretation to nonlinear forward equations using such models. This dependence can take various forms: for instance, the coefficients can depend on the solution measure through moments~\cite{Dawson83}, \cite{DZ78}, convolution with a given kernel~\cite{CMV03}, \cite{Malrieu2003}, or a cumulative distribution function~\cite{BT97}, \cite{JM08}. The model~\eqref{eq:model} belongs to the particularly interesting class of McKean—Vlasov diffusions, also known as Nemytskii-type McKean-Vlasov SDEs, in which the dependence on the solution measure is through its density rather than integral functionals; see Barbu and R\"ockner~\cite{BR2024} for a systematic treatment. Such a dependence structure can be used for modelling the phenomena in which the drift is modulated by the local density. A natural example comes from describing collective motion: for instance, Hughes~\cite{Hughes2002} proposes a model for pedestrian flows in which walking speed depends on the local population density and decreases as congestion grows. Another illustration comes from kinetic models, where Kaniadakis and Quarati~\cite{KQ1994} employed the density-dependent drift with quadratic confinement for describing quantum gases: modifying the classical linear drift by a density-dependent factor, they recover Fermi—Dirac and Bose—Einstein distributions at equilibrium. 

On the theoretical side, such a singular dependence on the solution law poses a lot of challenges. Since the coefficients lack continuity in the measure component with respect to weak or Wasserstein convergence, even such fundamental properties as wellposedness require more careful investigation, as most of the results on McKean—Vlasov SDEs become inapplicable; see, e.g.,~\cite{Grube2024}. At the level of particle approximation, since the empirical measure is atomic and does not have a density, one has to define a suitable density approximation to define a particle system converging to~\eqref{eq:model} or the corresponding equilibrium. The usual approach is to use delocalisation, i.e., convolve the empirical measure with a smooth kernel; see, e.g., the recent paper~\cite{SongHaoYe2026}. However, even for \(N\) independent draws from the unknown \(s\)-H\"older density, a \(d\)-dimensional kernel estimate with sufficiently many vanishing moments and bandwidth \(h\) has bias \(O(h^s)\) for some \(s>0\) and variance \(O((Nh^d)^{-1})\) yielding a pointwise mean squared error of order 
\(N^{-2s/(2s+d)}\) after bandwidth optimisation. Achieving a faster convergence rate hence requires developing another density approximation, for which both the theoretical reconstruction and particle approximation errors will be quantifiable. 

The considered problem gets further complicated by the fact that \(\Psi\) is unbounded in \(x\), since the classical framework for Nemytskii-type McKean--Vlasov diffusions assumes the spatial boundedness of the drift; see, e.g., \cite{BR2024} and~\cite{Grube2024}. The wellposedness of~\eqref{eq:model} with the unbounded potential 
\(\Psi(x)=1+|x|^2\), in which case it can be considered as a generalisation of the Ornstein-Uhlenbeck process, was a topic of our recent  work~\cite{BM2026-ou}. For the particle approximation, spatial growth of the confining force implies that the density reconstruction errors get amplified by a large factor away from the origin. To remedy this problem, we assume that \(\Xi_0\) is \(\beta\)-H\"older and define a higher-order polynomial approximation of the unknown density from annular particle counts with radial discretisation step \(h\). Since due to the tail behaviour of the stationary density the remainder of such an approximation decays exponentially, this allows to absorb the spatially unbounded factor \(\nabla\Psi(x)\) and hence control both the approximation bias and sampling fluctuations. We show that the theoretical bias of the resulting estimator is \(h^{\beta+1}\), while the weighted mean-square bound per particle under \(\pi^{\otimes N}\) is of order \(\min\{1,(Nh)^{-1}\}\), hence improving the rate \((Nh^d)^{-1}\) of the naive kernel-based estimator. For the corresponding \(N\)-particle system, we show that the R\'enyi divergence \(D_q(P_t^N\Vert \pi^{\otimes N})\) of the interacting law \(P_t^N\) relative to the law \(\pi^{\otimes N}\) of independent stationary particles is of order 
\(Ne^{-\lambda_q t}D_q(p_0\Vert\pi)+O(\min\{N,h^{-1}\}+Nh^{2(\beta+1)})\) with some \(\lambda_q>0\). By the superadditivity of relative entropy, this implies the bound of near-parametric order \(kN^{-2(\beta+1)/(2\beta+3)}\) for the Kullback-Leibler divergence between the \(k\)-marginal particle law \(P_t^{N,k}\) and \(\pi^{\otimes k}\) after bandwidth optimisation. For arbitrary admissible initialisation, this rate holds after time 
\(T_N\asymp \log N\), while for particles initialised independently from \(\pi\), the bound holds uniformly in time, hence yielding the classical propagation of chaos result.

\section{Model and assumptions}
Consider the McKean--Vlasov diffusion~\eqref{eq:model} alongside its Fokker--Planck equation
\begin{equation}\label{eq:model-pde}
 \partial_t p_t=\Delta p_t+\nabla\cdot(p_t\Xi_0(p_t)\nabla\Psi),
\end{equation}
In what follows, we are working under the three structural assumptions.
\begin{assumption}\label{as:potential}
Let $d\geq1$ and $\beta>1$. Set
\[
 s=\beta+1=m+\gamma,\qquad
 m=\lceil\beta\rceil,\qquad\gamma=\beta+1-m\in(0,1].
\]
The potential is given by $\Psi(x)=\psi(|x|^2)$, where $|\cdot|$ denotes the Euclidean norm on $\R^d$, and $\psi\colon\R_+\to\R_+$ is such that 
$\psi(0)=0$,
$1/2<a\leq\psi'(z)\leq b<\infty$, and
$\psi\in C^{m,\gamma}_{\mathrm{loc}}([0,\infty))$.
Moreover, for fixed $0<C_\psi,M_\psi<\infty$ it holds that
\begin{align*}
 |\psi^{(j)}(z)|&\leq C_\psi(1+z)^{M_\psi},
 \quad 1\leq j\leq m,\\
 |\psi^{(m)}(z)-\psi^{(m)}(z')|
 &\leq C_\psi(1+z+z')^{M_\psi}|z-z'|^\gamma,
 \quad |z-z'|\leq 1.
\end{align*}
\end{assumption}
Note that the normalization $\psi(0)=0$ subtracts an additive constant and
changes no drift. In particular,
\begin{equation}\label{eq:geometry}
 a|x|^2\leq\Psi(x)\leq b|x|^2,\quad
 \nabla\Psi(x)=2\psi'(|x|^2)x,\quad
 x\cdot\nabla\Psi(x)\geq2a|x|^2.
\end{equation}
Our potential is hence a generalisation of the Ornstein-Uhlenbeck potential considered in~\cite{BM2026-chaos}.

\begin{assumption}\label{as:coefficient}
The function $\Xi_0:[0,\infty)\to(0,\infty)$ possesses the following properties:
\begin{enumerate}
    \item[(i)] \(\Xi_0\) is globally Lipschitz with constant $L_{\Xi_0}$;
    \item[(ii)] \(\Xi_0\) is such that $\kappa\leq\Xi_0(u)\leq K$ for all $u\in[0,\infty)$ with $K/\kappa\leq2$;
    \item[(iii)] On the true stationary density range $[0,\pi(0)]$, it has smoothness
$\Xi_0\in C^{m-1,\gamma}$ with fixed norm bound \(H_{\Xi_0}\).
\end{enumerate}
\end{assumption}
\begin{assumption}\label{as:initial}
The initial density $p_0$ 
%is either a stationary probability solution of~\eqref{eq:model-pde}, or it 
is radial, belongs to $L^1\cap L^\infty$, and satisfies
$p_0(x)\leq c_{\rm in}e^{-b_{\rm in}|x|^2}$ with
$b_{\rm in}>\kappa/2$. 
\end{assumption}
\begin{remark}
The lower bound for \(a\) in Assumption~\ref{as:potential},
upper bound for \(K/\kappa\) in Assumption~\ref{as:coefficient}, as well as the Gaussian bound in Assumption~\ref{as:initial}, are motivated by~\cite{BM2026-ou} establishing the wellposedness of~\eqref{eq:model} with the Ornstein-Uhlenbeck potential \(\Psi(x)=1+|x|^2\) under these conditions. The wellposedness of~\eqref{eq:model} for a more general class of potentials given in Assumption~\ref{as:potential} is assumed throughout the present paper. Note that, since as will be shown in Section~\ref{sec:stationary}, the stationary density \(\pi\) satisfies
\(\pi(x)\leq \pi(0)e^{-a\kappa|x|^2}\), Assumption~\ref{as:initial} also permits stationary initialisation.
\end{remark}

In the considered setting, our contributions are as follows.
\begin{enumerate}
\setlength{\itemsep}{0pt}
\item We characterise the unique stationary density as 
\(\pi(x)=Q(\Psi(x))\) with \(Q\) determined by a scalar differential equation,
and prove a logarithmic Sobolev inequality for \(\pi\) (Theorems~\ref{th:stationary-converse-paper} and~\ref{th:LSI}).
\item We introduce a clipped polynomial reconstruction of the radial profile from leave-one-out annular counts, achieving a squared drift bias of order \(h^{2s}\), with \(h\) being the bandwidth. Compared to the classical \(d\)-dimensional kernel density estimate, our approach also reduces the sampling error from \((Nh^d)^{-1}\) to \((Nh)^{-1}\).
\item Under a smallness condition on \(L_{\Xi_0}\), we establish an upper bound for the discrepancy between the law 
\(P_t^N\) of \(N\) interacting particles and the law 
\(\pi^{\otimes N}\) of independent particles starting from 
\(\pi\) in terms of the R\'enyi divergence. With 
\(h=N^{-1/(2s+1)}\), it yields the bound
\(\mathrm{KL}(P^{N,k}_{t}\Vert\pi^{\otimes k})=O(kN^{-2s/(2s+1)})\) for \(P^{N,k}_{t}\) the \(k\)-particle marginal law of the \(N\)-particle system at time \(t\), which holds
uniformly in time for particles starting from \(\pi^{\otimes N}\) and after \(O(\log N)\) for those initialised at \(p_0^{\otimes N}\) (Theorem~\ref{thm:chaos} and Corollary~\ref{cor:chaos}).
\end{enumerate}

\subsection*{Organisation of the paper}

Section~\ref{sec:literature} presents recent developments relevant to the considered problem. 
Section~\ref{sec:stationary} identifies the law that the particles should approximate. It is shown that the stationary density has the form \(\pi(x)=Q(\Psi(x))\), where $Q'=-Q\,\Xi_0(Q)$, with the value at the origin fixed by normalisation to unity. Theorem~\ref{th:LSI} gives the logarithmic Sobolev inequality for \(\pi\). It will be of great importance in Section~\ref{sec:chaos}, where it is used to control the entropy term that arises when estimating fluctuations of the annular counts, and again to bound the full R\'enyi divergence by a multiple of the gradient term in its evolution equation. Lemma~\ref{le:Taylor} shows that 
\(r\mapsto Q(\psi(r^2))\) can efficiently be approximated by a degree-\(m\) Taylor polynomial, with the remainder decreasing exponentially in the tails, where the growing confining force could otherwise magnify the bias.

Section~\ref{sec:particles} turns the reconstruction into a particle drift. For each particle we divide the fraction of the other particles in each annulus by its exact volume. This estimates the spatial density even in the central ball. Lemma~\ref{lem:bias} controls the deterministic error after multiplication by the confining force. Theorem~\ref{th:occupancy} bounds an exponential moment of the fluctuations under independent draws from $\pi$, which allows those fluctuations to be controlled in the entropy estimate for interacting particles.

Section~\ref{sec:chaos} provides the main result on the quantitative particle approximation of equilibrium. This convergence is studied in terms of the R\'enyi divergence \(D_q\), whose expression in terms of the \(q\)-th power of the density ratio lets us combine the logarithmic Sobolev inequality for \(\pi^{\otimes N}\) given in Section~\ref{sec:stationary} with the occupancy bound derived in Section~\ref{sec:particles}. Proposition~\ref{prop:Dq-init} states that under the considered assumptions there always exists \(q\in(1,2)\) such that \(D_q\) is bounded at initial time.
Theorem~\ref{thm:chaos} 
establishes an upper bound for the R\'enyi divergence between the interacting and i.i.d.\ stationary laws, showing that the contribution of the initial distribution decays exponentially in time, while the other two terms come from the finite number of particles and the radial mesh. Since \(D_q\) dominates relative entropy for \(q>1\), this also gives a relative entropy bound for each \(k\)-particle marginal with respect to \(\pi^{\otimes k}\). Corollary~\ref{cor:chaos} balances the two terms from Theorem~\ref{thm:chaos} by choosing $h=N^{-1/(2s+1)}$, giving a bound for \(\mathrm{KL}(P^{N,k}_{t}\Vert\pi^{\otimes k})\). For particles initialised at \(\pi^{\otimes N}\), this is a uniform in time propagation of chaos.

Appendix~\ref{sec:proofs} gives the proofs of the main results; where relevant, we also present proof sketches in the main text. Appendix~\ref{sec:aux} establishes the stability of the polynomial reconstruction, the bounds for particle counts and the analytic estimates used in the R\'enyi comparison.

\section{Literature review}\label{sec:literature}
While particle approximation for McKean--Vlasov diffusions with classical mean-field interactions has been extensively studied (see, e.g.,~\cite{BT97}, \cite{CDiez2022}, \cite{Malrieu2003}, \cite{Sznitman1991}), quantitative particle approximation under local density dependence remains comparatively less developed. 
As was mentioned in the introduction, the key difficulty lies in the fact that the empirical measure is atomic, which requires a subtle density reconstruction. A usual approach is to regularise the empirical law by using a kernel with bandwidth vanishing as the number of particles increases. 
This naturally leads to moderately interacting particle systems, where interaction range decreases as the number of particles grows. Oelschl\"ager~\cite{Oelschlager1985} established a law of large numbers in such setting; Jourdain and M\'el\'eard~\cite{JM98} proved the path-space propagation of chaos and studied fluctuations for diffusions with locally density-dependent coefficients. More recently, Song, Hao and Ye~\cite{SongHaoYe2026} established convergence rates for the mollified empirical density as well as marginal densities and particle trajectories in case of bounded density-dependent drifts and an \(\alpha\)-stable noise. Unlike these papers, our setting considers a spatially unbounded drift, which requires a more careful density approximation as the reconstruction errors get weighted by a confining force.

In the context of approximating theoretical limits by interacting particle laws, relative entropy provides an efficient tool for controlling interaction errors. For mean-field systems with singular interaction kernels, Jabin and Wang~\cite{JabinWang2018} established quantitative propagation of chaos by combining relative entropy estimates with exponential moment bounds under the product law. Chen, Holzinger and Huo~\cite{ChenHolzingerHuo2025} adapted this approach to prove propagation of chaos in moderately interacting particle systems, coupling the entropy argument with regularised density estimates in \(L^2\) and hence avoiding exponential estimates. Our previous work~\cite{BM2026-chaos} establishes quantitative propagation of chaos for a density-dependent diffusion in the presence of an unbounded confining force having at most linear growth, including the Ornstein-Uhlenbeck potential, by using shifted histograms. This yields finite-time relative entropy bounds for the \(k\)-particle marginal with respect to \(p_t^{\otimes k}\) of order \(kN^{-2/(d+2)}\), up to logarithmic factors, with the dimension dependence coming from reconstructing the density over the entire spatial domain. In the present paper, we eliminate this dependence in the convergence rate exponent by employing the radial symmetry of the stationary density.

Radial symmetry plays a twofold role in our analysis. First, it allows to reduce the problem of density reconstruction to one dimension, while it is important to take into account the decreasing volume of the annuli near the origin; see Bak and Koo~\cite{BakKoo2023} for related difficulties in density estimation. Second, it facilitates the proof of logarithmic Sobolev inequality for the stationary law through a radial change of variables and the Holley--Stroock perturbation lemma; see also Cattiaux, Guillin and Wu~\cite{CattiauxGuillinWu2022} for functional inequalities for radial and nearly radial measures. The latter inequality is essential for controlling the approximation error at a long time. It was recently used by Lacker and Le Flem~\cite{LackerLeFlem2023} to establish sharp uniform-in-time marginal relative entropy bounds, and was a topic of the subsequent paper by Monmarch\'e, Ren and Wang~\cite{MonmarcheRenWang2024}, who derived more general conditions for such inequalities, hence extending the applicability of these propagation of chaos results. In our work, we combine the logarithmic Sobolev inequality obtained for the stationary density with occupancy bounds to quantify the particle approximation error at equilibrium.

\section{Stationary density, Log-Sobolev inequality and regularity}\label{sec:stationary}
For a globally Lipschitz
candidate coefficient $\xi$ with $\kappa\leq\xi\leq K$, define
\begin{equation}\label{eq:candidate-profile}
 \pi_\xi(x)=Q_\xi(\Psi(x)),\qquad
 Q_\xi'(v)=-Q_\xi(v)\xi(Q_\xi(v)),
 \quad v\geq 0,
 \qquad
 \int_{\R^d}Q_\xi(\Psi(x))dx=1.
\end{equation}
The function \(Q_\xi\) is hence a one-dimensional profile of the spatial density corresponding to \(\xi\): \(Q_\xi(v)\) is the value of the
stationary spatial density at points \(x\) with potential energy \(\Psi(x)=v\). For the true coefficient \(\Xi_0\), we denote $Q=Q_{\Xi_0}$ and $\pi=\pi_{\Xi_0}$. As shown by the following Theorem, the function
\(\pi_\xi\) defined in~\eqref{eq:candidate-profile} is in fact a stationary density corresponding to the candidate coefficient \(\xi\) in the weak sense, i.e., it is non-negative and satisfies
\begin{equation}\label{eq:stationary-weak-paper}
 \int_{\mathbb R^d}\pi_\xi(x)
 \bigl(\Delta\varphi(x)-\xi(\pi_\xi(x))    \nabla\Psi(x)\cdot\nabla\varphi(x)\bigr)
 \,dx=0,
 \qquad \varphi\in C_0^\infty(\mathbb R^d),
\end{equation}
for \(C_0^\infty(\mathbb R^d)\) the set of infinitely differentiable compactly supported functions on \(\R^d\).

\begin{theorem}
\label{th:stationary-converse-paper}
Under Assumption~\ref{as:potential} and Assumption~\ref{as:coefficient} (i)--(ii), there exists exactly one stationary
probability density \(\pi\) in the sense of~\eqref{eq:stationary-weak-paper} with \(\xi=\Xi_0\). It is strictly positive, belongs to \(W^{1,r}_{\mathrm{loc}}(\R^d)\) for any \(1<r<\infty\), has the
form~\eqref{eq:candidate-profile},
and satisfies the zero-flux condition
\begin{equation}\label{eq:zero-flux}
 \nabla\pi+\pi\Xi_0(\pi)\nabla\Psi=0.
\end{equation}
Moreover, \(\pi\) has finite second moment and Fisher information.
\end{theorem}
\noindent\textit{Sketch of the proof.}
Solve $Q_A'=-Q_A\Xi_0(Q_A)$ with $Q_A(0)=A>0$. The mass of $Q_A(\Psi)$ increases continuously from zero to infinity with $A$, so there is a unique \(A\) such that \(\pi\) defined in~\eqref{eq:candidate-profile} is a probability density. The zero-flux condition follows. For another stationary density 
\(\widetilde{\pi}\), set 
\(F(x):=g(\widetilde{\pi}(x))+\Psi(x)\), where \(g'(r)=1/(r\Xi_0(r))\). One can show that, for any \(k\) fixed, 
\(\int_{|F|<k}\widetilde{\pi}\Xi_0(\widetilde{\pi})|\nabla F|^2\,dx=0\), 
implying by dominated convergence that \(\nabla F=0\) almost everywhere. Hence, \(F(x)=\mu\), and by the properties of \(g\) the density \(\widetilde{\pi}\) satisfies~\eqref{eq:candidate-profile}. The mass normalisation yields that \(\mu\) is unique and hence \(\widetilde{\pi}=\pi\). Regularity follows from the local boundedness of the frozen drift \(B:=\Xi_0(\widetilde{\pi}(x))\nabla\Psi(x)\) and the fact that \(|B|\in L^\alpha_{\mathrm{loc}}(dx)\) for any \(\alpha>d\).\qed

\begin{remark}\label{rem:stationary}
    The representation~\eqref{eq:candidate-profile} of the stationary profile \(Q\) yields two-sided Gaussian bounds for \(\pi\), namely,
    \begin{equation}\label{eq:pi-Gauss1}
        \pi(0)e^{-K\Psi(x)}
        \leq \pi(x)
        \leq \pi(0)e^{-\kappa\Psi(x)},
    \end{equation}
    or, slightly cruder, given the normalisation \(\int_{\R^d}\pi(x)\,dx=1\) and~\eqref{eq:geometry},
    \begin{equation}\label{eq:pi-Gauss2}
        \left(
        \frac{a\kappa}{\pi}
        \right)^{d/2}
        e^{-K\Psi(x)}
        \leq \pi(x)
        \leq \left(
        \frac{bK}{\pi}
        \right)^{d/2}e^{-\kappa\Psi(x)}.
    \end{equation}
Moreover, since~\eqref{eq:candidate-profile} implies that
\begin{equation}\label{eq:tailcomparison}
Q(v)
=Q(0)\exp\left\{
-\Xi_0(0)v
-D(v)
\right\},
\quad D(v):=\int_0^v \left(
\Xi_0(Q(u))-\Xi_0(0)
\right)\,du,
\quad v\geq 0,
\end{equation}
and by Assumption~\ref{as:coefficient} it holds that
\[
|D(v)-D(w)|
\leq L_{\Xi_0}Q(0)\int_w^v e^{-\kappa u}\,du
\leq L_{\Xi_0}Q(0)/\kappa,
\quad \forall 0\leq w<v,
\]
it follows that \(\operatorname{osc}D\leq L_{\Xi_0}Q(0)/\kappa\) and \(D(0)=0\), so \(\pi\) is a bounded perturbation of the probability measure proportional to \(\exp\{-\Xi_0(0)\Psi(x)\}\). 
\end{remark}

One of the key consequences of the tail comparison established in Remark~\ref{rem:stationary} is that the stationary density \(\pi\) satisfies the logarithmic Sobolev inequality. 

\begin{theorem}\label{th:LSI}
The stationary density \(\pi\) satisfies the logarithmic Sobolev inequality
\[
 \Ent_\pi(f^2)\leq C_\pi\int|\nabla f(x)|^2\pi(x)\,dx
\]
for any sufficiently smooth \(f\) with the constant
\begin{equation}\label{eq:LSIconstant}
 C_\pi:=\frac{1}{a\Xi_0(0)}
          \left(\frac ba\right)^{d/2+2}
          \exp\left\{
          \frac{L_{\Xi_0} Q(0)}{\kappa}
          \right\}.
\end{equation}
\end{theorem}
\noindent\textit{Sketch of the proof.} The profile equation~\eqref{eq:candidate-profile} shows that \(\pi\) is a bounded perturbation of \(\nu(dx)\propto \exp\{-\Xi_0(0)\Psi(x)\}\,dx\). The radial change of variables \(|x|\mapsto\sqrt{\psi(|x|^2)}\) transforms \(\nu\) into a Gaussian measure multiplied by a Jacobian factor bounded above and away from zero. The Holley–Stroock lemma gives the inequality in the transformed coordinates, the Lipschitz inverse map transfers it to \(\nu\), and a second application of the lemma gives it for \(\pi\).\qed

Finally, apart from the Gaussian bounds and tail comparison established in Remark~\ref{rem:stationary}, the relation~\eqref{eq:candidate-profile} allows to establish improved regularity of the stationary density under the considered assumptions. 
\begin{lemma}\label{le:Taylor}
    It holds that \(Q\in C^{m,\gamma}([0,\infty))\) with \(m,\gamma\) given in Assumptions~\ref{as:potential} and~\ref{as:coefficient}, and moreover,
    the degree-\(m\) Taylor polynomial \(T_{r_0,m}\) of \(Q(\psi(r^2))\), \(r_0\geq 0\), satisfies
\begin{equation}\label{eq:Taylor}
 \sup_{r_0\leq r\leq r_0+(m+1)h}
 |Q(\psi(r^2))-T_{r_0,m}(r)|
 \leq C_\mathrm{Tay} h^s(1+r_0)^M e^{-\kappa a r_0^2},\qquad 0<h\leq1,
\end{equation}
with some \(C_\mathrm{Tay}
:=C(m,\gamma,a,b,\kappa,C_\psi,M_\psi,Q(0),H_{\Xi_0})>0\) 
%\(H_{\Xi_0}
%:=\Vert\Xi_0\Vert_{C^{m-1,\gamma}[0,Q(0)]}\),
and \(M:=C(\gamma,m,M_\psi)>0\).
\end{lemma}

\section{Radius-shell reconstruction and particle dynamics}\label{sec:particles}
\subsection{Approximation idea}

We now turn towards the construction of the particle system approximating the stationary law of~\eqref{eq:model}. The main difficulty is that the density dependence prevents direct substitution of the atomic empirical measure into the drift. While the classical delocalisation replaces it by a mollified empirical density (see, e.g., Jourdain and M\'el\'eard~\cite{JM98}), standard coupling estimates inherit kernel derivatives that diverge as the bandwidth vanishes, producing exponential Gronwall losses unfavourable for our quantitative objectives. The approach suggested in~\cite{BM2026-chaos} and based on shifted histogram analysis avoids this instability, but its proved bound balances an approximation term \(h^2(1+|\log h|)\) against occupancy fluctuations of order \((Nh^d)^{-1}\): smaller cells reduce averaging error but contain fewer particles. This yields an entropy bound \(N^{-2/(d+2)}\), up to logarithms, which is much slower than the target upper bound of \(N^{-2(\beta+1)/(2\beta+3)}\) (again up to logarithmic factors) available in the case of i.i.d.\ observations from the stationary density~\cite{BM2026-stat}.

The present paper exploits the higher smoothness of \(\Xi_0\) to approximate the stationary radial profile by Taylor polynomials, reducing reconstruction from annular averages to polynomial coefficient recovery. Radiality then allows a one-dimensional partition of the radius, yielding a fluctuation term of order \((Nh)^{-1}\) rather than \((Nh^d)^{-1}\).
More precisely, for $N\geq2$ and $0<h\leq1$, use base radius cells $J_j:=[jh,(j+1)h)$, where \(j\in\{0,1,\dots\}\), and
nested containing annuli
\[
 C_{j,k}:=\{x:jh\leq|x|<(j+k)h\},\quad
 v_{j,k}:=\frac{\omega_dh^d}{d}\left( 
 (j+k)^d-j^d
 \right),
 \quad 1\leq k\leq m+1,
\]
where \(\omega_d:=|\mathbb{S}^{d-1}|\).
Define the exact-volume moment matrix and reconstruction coefficients
\begin{align}
 M_j(k,n)&=\frac{\int_0^k u^n(j+u)^{d-1}du}
                      {\int_0^k(j+u)^{d-1}du},
       &&0\leq n\leq m,\label{eq:M}\\
 (a_{j,1}(u),\ldots,a_{j,m+1}(u))
   &=(1,u,\ldots,u^m)M_j^{-1},&&0\leq u\leq1.
\end{align}
Note that the coefficients \(a_{j,k}\) and the radial partition are fixed in advance, independently of the function being reconstructed. The evaluation point \(x\) determines the cell index \(j\) and the argument \(u=(|x|-jh)/h\).
It can be seen that for any 
\[
\widetilde{\mathsf{P}}(x)
:=\mathsf{P}\left(\frac{|x|-jh}{h}\right),
\quad 
\mathsf{P}(u)=\sum_{n=0}^m c_n u^n,
\quad x\in\R^d,
\quad u:=\frac{|x|-jh}{h},
\]
the weighted average on \([0,k]\), \(1\leq k\leq m+1\), is given by
\[
b_k:=\frac{1}{|C_{j,k}|}
\int_{C_{j,k}} \widetilde{\mathsf{P}}(x)\,dx
=\frac{\int_0^k \mathsf{P}(u)(j+u)^{d-1}\,du}{\int_0^k (j+u)^{d-1}\,du}
=\sum_{n=0}^m M_j(k,n)c_n.
\]
By Lemma~\ref{lem:M-matrix}, the matrix \(M_j\) is invertible for any \(j\geq 0\), and it holds that
\begin{equation}\label{eq:Adm-bound}
\sup_{j,u}\sum_{k=1}^{m+1} |a_{j,k}(u)|
\leq
\sup_{j\ge0}
\sum_{n=0}^m\sum_{k=1}^{m+1}
\bigl|(M_j^{-1})_{nk}\bigr|
=:A_{d,m}
<\infty.
\end{equation}
For a given function \(f\), define
\[
\mathcal{Q}_h f(x)
:=\sum_{k=1}^{m+1}
a_{j,k}\left(
\frac{|x|-jh}{h}
\right)
\frac{1}{|C_{j,k}|}
\int_{C_{j,k}}
f(y)\,dy,
\quad x\in\R^d;
\]
on each interval \([jh,(j+1)h)\), it defines a polynomial of degree at most \(m\), determined by the exact averages of \(f\) over \(m+1\) nested annuli. The function \(\mathcal{Q}_h \pi\) can then be used to approximate the stationary density \(\pi\). Indeed, as was shown in Lemma~\ref{le:Taylor}, \(\pi\) is \(m\) times differentiable, and can efficiently be approximated by its Taylor polynomial \(T_{r_0,m}\) on \([r_0,r_0+(m+1)h]\) for \(0<h\leq 1\). Decomposing 
\(\pi=T_{r_0,m}+\varepsilon_{r_0,m}\), noticing that \(Q_h T_{r_0,m}=T_{r_0,m}\) and using~\eqref{eq:Taylor}, we then get
\begin{multline}\label{eq:Q_h-error}
|\mathcal{Q}_h \pi-\pi|
=|\mathcal{Q}_h T_{r_0,m}+\mathcal{Q}_h\varepsilon_{r_0,m}
-T_{r_0,m}-\varepsilon_{r_0,m}|
=|\mathcal{Q}_h\varepsilon_{r_0,m}-\varepsilon_{r_0,m}|\\
\leq (1+A_{d,m})\sup_{r_0\leq r\leq r_0+(m+1)h} |\varepsilon_{r_0,m}|
\leq C_\mathrm{Tay}(1+A_{d,m})h^s(1+r_0)^M e^{-\kappa a r_0^2},
\end{multline}
which yields the error of order \(h^s\).

\subsection{Empirical reconstruction and theoretical bias}
With these ideas in mind, and since one expects that \(p_T\to\pi\) for \(T\) large enough, define, for \(x_i\) with \(|x_i|\in J_j\), the empirical reconstruction
\begin{equation}\label{eq:estimator}
 R_i^{N,h}(x)=\Clip\left(
  \sum_{k=1}^{m+1}a_{j,k}\left(
\frac{|x_i|-jh}{h}
\right)\Clip\left(
    \frac{\sum_{\ell\ne i}{\bf1}_{C_{j,k}}(x_\ell)}
         {(N-1)v_{j,k}}\right)\right),
\end{equation}
where \(\Clip(u):=\min\{R,\max\{0,u\}\}\) with some clipping level \(R>(bK/\pi)^{d/2}\); given~\eqref{eq:pi-Gauss2}, this ensures \(R>\pi(x)\) for all \(x\in\R^d\). The inner clipping stabilises the estimator in case of the small annular volume, while the outer one ensures that the argument remains non-negative. 
Its theoretical analogue is
\[
\mathcal{R}_h \pi(x)
=\Clip(\mathcal{Q}_h \pi(x))
=\Clip\left(
\sum_{k=1}^{m+1}a_{j,k}\left(
\frac{|x|-jh}{h}
\right)
\frac{1}{|C_{j,k}|}
\int_{C_{j,k}}
\pi(y)\,dy
\right),
\quad x\in\R^d,
\]
the inner clipping being inactive due to the exact average always lying in 
\([0,\|\pi\|_\infty]\subset[0,R]\). As was already discussed in~\eqref{eq:Q_h-error}, the theoretical bias of this approximation is determined by the bandwidth \(h\) and smoothness \(s\), and has an order \(h^{s}\). Together with Assumptions~\ref{as:potential} and~\ref{as:coefficient}, this immediately yields a similar bound for the corresponding drift approximation error.
\begin{lemma}\label{lem:bias}
    Under Assumptions~\ref{as:potential} and~\ref{as:coefficient}, it holds that
    \begin{equation}\label{eq:bias}
\sup_{x\in\R^d} 
|\nabla\Psi(x)|^2 
    |\Xi_0(\mathcal{R}_h \pi(x))
    -\Xi_0(\pi(x))|^2
    \leq C_{\mathrm{bias}}h^{2s}
\end{equation}
with 
\(C_\mathrm{bias}=
(2C_\mathrm{Tay}L_{\Xi_0} b(1+A_{d,m})\exp\{(M+1)^2/(4\kappa a)\})^2\), 
uniformly in \(N\) and \(h\).
\end{lemma}

\subsection{Particle system and occupancy bound}

Given the ideas above, the particle system can then be defined as
\begin{equation}\label{eq:particles}
 dX_t^{i,N}=-\XiT(R_i^{N,h}( X_t^N))\nabla\Psi(X_t^{i,N})dt
              +\sqrt2\,dW_t^i,
 \qquad  X_0^N\sim p_0^{\otimes N},
\end{equation}
where \(W^1,\dots,W^N\) are independent standard \(d\)-dimensional Brownian motions, independent of \(X_0^N\).
The particle drift
\(b_i^{N,h}(x):=-\XiT(R_i^{N,h}(x))\nabla\Psi(x_i)\)
is Borel measurable and satisfies \(|b_i^{N,h}(x)|\leq 2Kb|x_i|\). Since the initial law has finite second moment, the classical localisation and Girsanov argument applies and yields a unique nonexplosive weak solution; the proof essentially follows the same lines as in Lemma 4.1 of~\cite{BM2026-chaos}.

For the main equilibrium approximation result, we are comparing the interacting particle law \(P_t^N\) with the law \(\pi^{\otimes N}\) of independent stationary particles. The resulting drift discrepancy contains the sampling error of the empirical reconstruction around \(\mathcal R_h\pi\). Theorem~\ref{th:occupancy} controls an exponential moment of the error
\begin{equation}\label{eq:S-h-def}
 S_h(\widetilde{{X}})
 =\sum_{i=1}^N(1+|\widetilde{X}_i|^2)
        |R_i^{N,h}(\widetilde{{X}})-\mathcal R_h\pi(\widetilde{X}_i)|^2,
\end{equation}
where \(\widetilde{{X}}\sim \pi^{\otimes N}\), under the law of stationary particles, allowing entropy duality to estimate its contribution to the R\'enyi comparison later. More precisely, it establishes an exponential-moment estimate with a cost \(O(\min\{N,h^{-1}\})\), where the dependence on \(h^{-1}\) comes from the radial partition. 
\begin{theorem}\label{th:occupancy}
There exist fixed \(\theta_{\rm rec}, C_{\mathrm{occ}}>0\) possibly depending on \(a,b,d,\kappa,K,m,R\)
such that
\begin{equation}\label{eq:occupancy}
 \log\E_{\pi^{\otimes N}}[
 \exp\{\theta S_h(\widetilde{X})\}
 ]
 \leq C_{\mathrm{occ}}\theta\min\{N,h^{-1}\},\qquad 0\leq\theta\leq\theta_{\rm rec},
\end{equation}
uniformly in \(h\) and \(N\).
\end{theorem}

\noindent\textit{Sketch of the proof.} The quantity~\eqref{eq:S-h-def} compares the empirical reconstruction $R_i^{N,h}(\widetilde{X})$ at each particle with $R_h\pi(\widetilde{X}_i)$, the reconstruction obtained from the exact annular averages. This reconstruction uses overlapping annuli, but these can be grouped into a fixed number of partitions. For annuli of width $kh$, group the starting indices $j$ according to their residue modulo $k$. Within each group the annuli are disjoint and, after adding the initial ball if necessary, cover the whole space. The $m+1$ possible widths give $(m+1)(m+2)/2$ partitions in total.

Consider one partition \(\mathcal{P}\) and define
\[
\mathcal{S}_\mathcal{P}
=\sum_{B\in\mathcal{P}}
\zeta_B (1+\sup_B|x|^2)
\left|
\Clip\left(
\frac{(\zeta_B-1)_+}{(N-1)|B|}
\right)
-\frac{1}{|B|}\int_B \pi(x)\,dx
\right|^2
\]
for cells \(B\) and \(\zeta_B:=\#\{i\colon \widetilde{X}_i\in B\}\). If a cell \(B\) contains \(\zeta_B\) particles, each of them uses the same leave-one-out count \(\zeta_B-1\). Under \(\pi^{\otimes N}\), the counts \(\zeta_B\) in a partition are multinomial. Lemma~\ref{lem:log-U-D} treats overestimation and underestimation of the cell density separately; the former quantity is nondecreasing in \(\zeta_B\), while the latter one has a nonincreasing majorant. Since the multinomial counts are negatively associated, one can then use the Cauchy-Schwarz inequality to bound 
\(
\log \E[\exp\{\theta\mathcal{S}_\mathcal{P}\}]
\)
by the sum of log exponential moments of over- and underestimation along the cells, reducing the partition estimate to a sum of single-cell bounds.

By Lemma~\ref{lem:log-U-D}, each log exponential moment is bounded by a function decaying as a positive power of the average density in the cell. The Gaussian tails of \(\pi\) established in Remark~\ref{rem:stationary} therefore give a sum of order \(\sum_{j\geq0}\exp\{-\text{const}(jh)^2\}=O(h^{-1})\) along the radial mesh. Combining the partitions yields 
\(\log\E_{\pi^{\otimes N}}[\exp\{\theta S_h(\widetilde{X})\}]\leq C\theta h^{-1}\) 
for \(\theta\) small enough. At the same time, clipping also gives the trivial bound 
\(S_h\leq R^2\sum_i(1+|\widetilde{X}_i|^2)\), whose log exponential moment is \(O(\theta N)\) by independence. Taking the minimum between two bounds proves~\eqref{eq:occupancy}.
\qed

\section{R\'enyi comparison with the stationary product law}\label{sec:chaos}

We can now state the main result. First note that the R\'enyi divergence is finite at time zero.
\begin{proposition}\label{prop:Dq-init}
There exists \(q\in(1,2)\) such that 
\[
D_q(p_0\Vert \pi)
:=\frac{1}{q-1}
\log\int_{\R^d}
\left(
\frac{p_0(x)}{\pi(x)}
\right)^q
\pi(x)\,dx
<\infty.
\]
In case \(\Xi_0(0)b\leq b_{\mathrm{in}}\) the R\'enyi divergence \(D_q(p_0\Vert \pi)\) is finite for any \(q>1\).
\end{proposition}

The following theorem characterises the R\'enyi divergence between the particle law \(P_t^{N}\) and \(\pi^{\otimes N}\) in terms of the divergence at initial time, approximation bias~\eqref{eq:bias} and the occupancy bound~\eqref{eq:occupancy}.
\begin{theorem}\label{thm:chaos}
    Let \(q\in(1,2)\) be such that 
    %\(q<\Xi_0(0)b/(\Xi_0(0)b-b_{\mathrm{in}})\), 
    \(D_q(p_0\Vert \pi)\) is finite, and assume that 
    \(\varepsilon_q:=1-L_{\Xi_0}bq\sqrt{C_\pi/\theta_{\mathrm{rec}}}>0\).
    Under Assumptions~\ref{as:potential}--\ref{as:initial}, it holds, for the particle system~\eqref{eq:particles} and any \(N\geq 2\), \(0<h\leq 1\) and \(t\geq 0\),
    \begin{multline}\label{eq:D-q-bound}
        D_q(P_t^N\Vert\pi^{\otimes N})
        \leq Ne^{-\lambda_q t}
        D_q(p_0\Vert\pi)\\
        +\frac{q^2C_\pi}{2\varepsilon_q^2}\left(
        1-e^{-\lambda_q t}
        \right)\left(
        C_{\mathrm{occ}}
        (2bL_{\Xi_0})^2
        \min\{N,h^{-1}\}
        +C_{\mathrm{bias}}Nh^{2s}
        \right),
    \end{multline}
    where 
    \(\lambda_q:=2\varepsilon_q/(qC_\pi)\).
\end{theorem}
\noindent\textit{Sketch of the proof.} Let \(\Pi_N\) be the law corresponding to \(\pi^{\otimes N}\). The proof first kills the particle process on leaving a bounded cube, so that its R\'enyi divergence \(F_H(t)\) can be differentiated rigorously. If \(f_t^H\) is the density of the surviving particle law at time \(t\) relative to \(\Pi_N\), set \(d\nu_t^H=(f_t^H)^q\,d\Pi_N/\int (f_t^H)^q\,d\Pi_N\) and \(I=\int_{\{f_t^H>0\}}|\nabla\log f_t^H|^2\,d\nu_t^H\). The forward equation gives
\[
F_H'(t)=-qI+q\int_{\{f_t^H>0\}}u\cdot\nabla\log f_t^H\,d\nu_t^H,
\]
where \(u\) is the difference between the particle drift and the equilibrium drift.

Insert the drift computed from the exact annular averages. This splits \(u\) into a deterministic reconstruction bias and a sampling error. Lemma~\ref{lem:bias} bounds the squared bias by \(C_{\mathrm{bias}}Nh^{2s}\). The squared sampling error is bounded by \((2bL_{\Xi_0})^2S_h(\widetilde{X})\) with \(S_h(\widetilde{X})\) defined in~\eqref{eq:S-h-def}. Theorem~\ref{th:occupancy} estimates the exponential moment of \(S_h(\widetilde{X})\) under \(\Pi_N\), while the derivative requires its expectation under \(\nu^H\). The Donsker-Varadhan variational inequality connects the two:
\[
\int_{D_H} S_h(x)\,d\nu_t^H(x)
\leq C_{\mathrm{occ}}\min\{N,h^{-1}\}
+\theta_{\mathrm{rec}}^{-1}\mathrm{KL}(\nu_t^H\|\Pi_N).
\]
The logarithmic Sobolev inequality established in Theorem~\ref{th:LSI} now enters twice. First, it bounds \(\mathrm{KL}(\nu_t^H\|\Pi_N)\) by \(q^2C_\pi I/4\). The smallness condition on \(L_{\Xi_0}\) ensures that the resulting term can be absorbed into the negative term \(-qI\). Second, Lemma~\ref{lem:KL-comparison} gives \(F_H\leq\mathrm{KL}(\nu_t^H\|\Pi_N)\), so the remaining dissipation controls \(F_H\) itself. This, by Young's inequality, yields
\[
F_H'(t)\leq-\lambda_q F_H(t)+\frac{q}{\varepsilon_q}
\left((2bL_{\Xi_0})^2C_{\mathrm{occ}}\min\{N,h^{-1}\}
+C_{\mathrm{bias}}Nh^{2s}\right).
\]
Integrating gives the factor \(e^{-\lambda_qt}\) on the initial discrepancy and the factor \((1-e^{-\lambda_qt})/\lambda_q\) on the two drift errors. The estimate is independent of the cube size. Letting \(H\to\infty\) by non-explosion and monotone convergence gives~\eqref{eq:D-q-bound} for the full particle law. \qed

Superadditivity of relative entropy allows to transfer the result of Theorem~\ref{thm:chaos} to the Kullback-Leibler divergence between the \(k\)-particle marginal \(P_t^{N,k}\) and \(\pi^{\otimes k}\). Optimising in \(h\) yields the following result.
\begin{corollary}\label{cor:chaos}
    Under the same assumptions as in Theorem~\ref{thm:chaos}, the choice 
    \(h_N=N^{-1/(2s+1)}\) yields
    \[
    \KL(P_{t}^{N,k}\Vert \pi^{\otimes k})
    \leq C_\mathrm{eq} k N^{-2s/(2s+1)}
    \]
    for 
    \[ 
    C_\mathrm{eq}:=2D_q(p_0\Vert\pi)
    +\frac{q^2C_\pi}{\varepsilon_q^2}\left(
    C_\mathrm{occ}(2bL_{\Xi_0})^2
    +C_\mathrm{bias}
    \right),
    \]
    any \(N\geq 2\), \(1\leq k\leq N\) and
    any time \(t\geq T_N\), where
    \(T_N:=C_T\log N\) with \(C_T\geq2s/((2s+1)\lambda_q)\).
\end{corollary}
\begin{remark}
    More generally, the bound above converges to zero whenever \(k=o(N^{2s/(2s+1)})\).
\end{remark}
\begin{remark}
In case of a stationary initialisation \(\pi^{\otimes N}\), the bound~\eqref{eq:D-q-bound} yields the uniform in time propagation of chaos.
\end{remark}
\begin{remark}
    Since by Remark~\ref{rem:stationary} and Assumption~\ref{as:coefficient} it holds that
    \[
    C_\pi
    \leq \frac{1}{a\kappa}\left(
    \frac{b}{a}
    \right)^{d/2+2}
    \exp\left\{
    \frac{L_{\Xi_0}}{\kappa}\left(
    \frac{bK}{\pi}
    \right)^{d/2}
    \right\},
    \]
    the sufficient condition for Theorem~\ref{thm:chaos} is 
    \[
    L_{\Xi_0}\leq L_*
    :=\min\left\{
    \left(
    \frac{\pi}{bK}
    \right)^{d/2}
    \kappa\log 2,\,
    \frac{1}{2q}\sqrt{\frac{\kappa\theta_{\mathrm{rec}}}{2b}}
    \left(
    \frac{a}{b}
    \right)^{d/4+3/2}
    \right\},
    \]
    which ensures \(\varepsilon_q\geq 1/2\). The possible choice for \(q\) is given by \(q:=1+\min\{1/3,b_{\mathrm{in}}/(2Kb)\}\), satisfying
    \[
    qb_{\mathrm{in}}-(q-1)\Xi_0(0)b
    \geq
    \begin{cases}
        \Xi_0(0)b>0,& \Xi_0(0)b\leq b_{\mathrm{in}},\\
        b_{\mathrm{in}}/2>0,& \Xi_0(0)b> b_{\mathrm{in}};
    \end{cases}
    \]
    the constant \(1/3\) is arbitrary and can be replaced with any other constant from \((0,1)\). 
\end{remark}

\section*{Funding}
The present research is supported by the Deutsche Forschungsgemeinschaft through the BE 3961/7-1 ``Statistische Inferenz f\"ur Teilchensysteme und McKean--Vlasov-SDEs mit singul\"aren Kernen''

\appendix
\section{Proofs}\label{sec:proofs}
\subsection{Proof of Theorem~\ref{th:stationary-converse-paper}}
It is immediate to check that the density given by~\eqref{eq:candidate-profile} is indeed a stationary density in the sense of~\eqref{eq:stationary-weak-paper}. Indeed, for any \(A>0\), one can solve $Q_A'=-Q_A\Xi_0(Q_A)$ with $Q_A(0)=A$. Scalar ODE uniqueness and the bounds on $\Xi_0$ give
\[
 Ae^{-Kv}\leq Q_A(v)\leq Ae^{-\kappa v},\qquad v\geq0,
\]
ensuring positivity of the solution. The total mass \(\int_{\R^d} Q_A(\Psi(x))\,dx\) is continuous and increasing in \(A\), satisfying by the above and~\eqref{eq:geometry} the two-sided bounds
\[
A\left(\frac{\pi}{bK}\right)^{d/2}
\leq \int_{\R^d} Q_A(\Psi(x))\,dx
\leq A\left(\frac{\pi}{a\kappa}\right)^{d/2},
\]
implying the existence of a unique \(A>0\) ensuring that \(\pi\) defined in~\eqref{eq:candidate-profile} is a probability density. The zero-flux condition~\eqref{eq:zero-flux} follows.

Now it remains to show uniqueness. Let \(\widetilde{\pi}\) be another stationary density satisfying~\eqref{eq:stationary-weak-paper}. In what follows, we aim at showing that 
\begin{equation}\label{eq:stationary-g}
F(x):=g(\widetilde{\pi}(x))+\Psi(x)=\mu,
\quad
g(r):=\int_1^r (s\Xi_0(s))^{-1}\,ds,
\quad r>0,
\end{equation}
for some unique constant \(\mu\in\R\), which, since \(g\colon (0,\infty)\to\R\) is a strictly increasing bijection, would imply 
\begin{equation}\label{eq:g-inverse}
\widetilde{\pi}(x)=g^{-1}(\mu-\Psi(x))=Q(\Psi(x));
\end{equation}
such a form of stationary density has been obtained in similar settings by~\cite{BR2024} and~\cite{BM2026-ou}, and our proof shares a lot of similarities with that of Lemma 2 in~\cite{BM2026-ou}.

First note that the frozen drift \(B:=\Xi_0(\widetilde{\pi}(x))\nabla\Psi(x)\) is locally bounded and moreover, \(|B|\in L^\alpha_{\mathrm{loc}}(dx)\) for any \(\alpha>d\). It hence follows from standard theory, see, e.g., Theorem 2.1 in~\cite{BRW2004}, that \(\widetilde{\pi}\in W^{1,\alpha}_{\mathrm{loc}}\) and has a continuous version which is strictly positive on \(\R^d\); taking \(\alpha>\max\{d,r\}\) with \(r>1\) yields \(\widetilde{\pi}\in W^{1,r}_{\mathrm{loc}}\) for any \(1<r<\infty\). Now choose a smooth concave function \(f_H\colon [0,\infty)\to\R\) such that \(0\leq f'_H\leq 1\) on \([0,\infty)\), 
\(f'_H=1\) on \([0,H]\), and \(f'_H=0\) on \([2H,\infty)\) with some \(H>0\) fixed. Using the smooth compactly supported function \(\varphi_H(x):=f_H(|x|^2)-f_H(2H)\) as a test function in~\eqref{eq:stationary-weak-paper}, 
we get, using~\eqref{eq:geometry} and Assumption~\ref{as:coefficient}(ii), 
\begin{multline*}
0
=\int_{\R^d} \widetilde{\pi}(x)\left(
\Delta\varphi_H(x)-B(x)\cdot\nabla \varphi_H(x)
\right)\,dx
\leq \int_{\R^d} \widetilde{\pi}(x)
f'_H(|x|^2)\left(
2d-4\kappa a|x|^2
\right)\,dx\\
\leq 2d-4\kappa a
\int_{\R^d} 
|x|^2\widetilde{\pi}(x)f'_H(|x|^2)\,dx.
\end{multline*}
By Fatou's lemma it then follows that 
\begin{equation}\label{eq:pi-2moment}
\int_{\R^d}|x|^2\widetilde{\pi}(x)\,dx\leq d/(2\kappa a),
\end{equation}
i.e., \(\widetilde{\pi}\) has a finite second moment, and, since this implies that \(|B|\in L^2(\widetilde{\pi}(x)\,dx)\) due to \(|B|\leq 2Kb|x|\), Theorem 2.1(iii) in~\cite{BRW2004} yields that its Fisher information is also finite due to
\begin{equation}\label{eq:pi-Fisher}
I(\widetilde{\pi})
:=\int_{\R^d} 
\frac{|\nabla\widetilde{\pi}(x)|^2}{\widetilde{\pi}(x)}\,dx
\leq \int_{\R^d} 
\widetilde{\pi}(x)|B(x)|^2\,dx
<\infty.
\end{equation}

We can now show that \(\widetilde{\pi}\) necessarily satisfies the zero-flux condition~\eqref{eq:zero-flux} and has the representation~\eqref{eq:candidate-profile}. Rewrite~\eqref{eq:stationary-weak-paper} as
\begin{equation}\label{eq:stationary-F}
\int_{\R^d} 
\widetilde{\pi}\Xi_0(\widetilde{\pi})
\nabla F\cdot\nabla \varphi=0,
\quad\varphi\in C_0^\infty(\R^d),
\end{equation}
with \(F\) defined in~\eqref{eq:stationary-g}; the established regularity of \(\widetilde{\pi}\) ensures that \(F\in W^{1,2}_{\mathrm{loc}}\). By~\eqref{eq:pi-2moment} and~\eqref{eq:pi-Fisher}, it holds that
\[
J(\widetilde{\pi})
:=\int_{\R^d} \widetilde{\pi}(x)\Xi_0(\widetilde{\pi}(x))
|\nabla F(x)|^2\,dx
\leq \frac{2}{\kappa}I(\widetilde{\pi})
+8Kb^2\int_{\R^d}
|x|^2\widetilde{\pi}(x)\,dx
<\infty.
\]
Choose a function \(\chi_H\in C_0^\infty(\R^d)\) such that
\[
0\leq\chi_H(x)\leq 1,\,\forall x\in\R^d,
\quad \chi_H(x)\equiv 1\, \forall x\in B_H,
\quad \chi_H(x)\equiv 0\, \forall x\in \R^d\setminus B_{2H},
\]
and \(|\nabla\chi_H(x)|\leq C/H\) for all \(x\in\R^d\) and some \(C>0\), where \(B_H\subset \R^d\) is a ball of radius \(H>0\). For \(k\geq 1\), let \(T_k(\cdot):=\max\{-k, \min\{k,\cdot\}\}\).
Since \(\chi_H T_k(F)\in H_0^1(B_{3H})\) and 
\(\widetilde{\pi}\Xi_0(\widetilde{\pi})\) is locally bounded, one can choose \(\varphi_n\in C_0^\infty(B_{3H})\) such that
\begin{multline*}
\left|
\int_{B_{3H}} 
\widetilde{\pi}\Xi_0(\widetilde{\pi})\nabla F
\cdot \nabla(\varphi_n-\chi_H T_k(F))\,dx
\right|\\
\leq \Vert \widetilde{\pi}\Xi_0(\widetilde{\pi})
\nabla F\Vert_{L^2(B_{3H})}
\Vert \nabla(\varphi_n-\chi_H T_k(F))\Vert_{L^2(B_{3H})}
\to 0,
\end{multline*}
so that \(\varphi_n\) converges to \(\chi_H T_k(F)\) in \(H_0^1(B_{3H})\). 
Testing~\eqref{eq:stationary-F} with \(\chi_H T_k F\) then yields 
\begin{multline*}
0
=\int_{\R^d}
\widetilde{\pi}
\Xi_0(\widetilde{\pi})\nabla F
\cdot\nabla(\chi_H T_k(F))\,dx\\
=\int_{\R^d}
\chi_H\mathbbm{1}\{|F|<k\}
\widetilde{\pi}\Xi_0(\widetilde{\pi})
|\nabla F|^2\,dx
+\int_{\R^d} T_k(F)\widetilde{\pi}\Xi_0(\widetilde{\pi})
\nabla F\cdot \nabla\chi_H\,dx.
\end{multline*}
Hence,
\begin{multline*}
\left|
\int_{\{|F|<k\}}
\chi_H\widetilde{\pi}\Xi_0(\widetilde{\pi})
|\nabla F|^2\,dx
\right|
=\left|
\int_{\R^d} T_k(F)\widetilde{\pi}\Xi_0(\widetilde{\pi})
\nabla F\cdot \nabla\chi_H\,dx
\right|\\
\leq \frac{Ck}{H}
\sqrt{J(\widetilde{\pi})
\int_{\R^d}\widetilde{\pi}\Xi_0(\widetilde{\pi})\,dx}
\leq \frac{Ck}{H}
\sqrt{K J(\widetilde{\pi})}
<\infty.
\end{multline*}
Letting \(H\to\infty\) for each \(k\) fixed, we get \(\int_{\{|F|<k\}}\widetilde{\pi}\Xi_0(\widetilde{\pi})
|\nabla F|^2\,dx=0\) by dominated convergence, and letting \(k\to\infty\) yields, by monotone convergence, that \(J(\widetilde{\pi})=0\). Since \(\widetilde{\pi}\Xi_0(\widetilde{\pi})>0\), this implies that \(\nabla F=0\) almost everywhere, i.e., there exists some \(\mu\in\R\) such that \(F(x)=\mu\). Observing that \(g\) defined in~\eqref{eq:stationary-g} is continuous and increasing from \(-\infty\) to \(+\infty\), with the range on the whole \(\R\), we conclude that \(g^{-1}\) is well-defined and \(\widetilde{\pi}\) satisfies~\eqref{eq:g-inverse}. The mass normalisation forces the uniqueness of \(\mu\) and identifies \(\widetilde{\pi}=\pi\).

\subsection{Proof of Theorem~\ref{th:LSI}}
As was discussed in Remark~\ref{rem:stationary}, the measure \(\pi(x)dx\) is a bounded perturbation of the measure \(\nu(dx)\propto \exp\{-\Xi_0(0)\psi(|x|^2)\}\). By the Holley--Stroock perturbation lemma (see, e.g., Theorem 1.1 in~\cite{CG2022}), it follows that \(\pi(x)dx\) satisfies the Log-Sobolev inequality with constant 
\[
C_\pi
\leq e^{\operatorname{osc}D}C_\nu
\leq \exp\left\{
\frac{L_{\Xi_0}Q(0)}{\kappa}
\right\}
C_\nu,
\]
provided that \(\nu\) satisfies it with some \(0<C_\nu<\infty\). While given the bounds~\eqref{eq:geometry} one would expect a Gaussian reference measure for \(\nu\), it is easy to see that this is not the case: indeed, the function 
\(\psi(z)=z+\sqrt{1+z}-1\) satisfies 
\(\psi(0)=0\) and \(\psi'(z)\in [1,3/2]\),
but the resulting measure 
\(\nu(dx)\propto \exp\{-\Xi_0(0)|x|^2\}
\exp\{-\Xi_0(0)(\sqrt{1+|x|^2}-1)\}\)
is not a bounded perturbation of the Gaussian measure. However, one can show that it is such under a suitable change of coordinates.

To this end, define the map 
\[
 T(x)=\frac{\sqrt{\psi(|x|^2)}}{|x|}x,\qquad T(0)=0.
\]
Its derivative is given by 
\[
DT(x)
=\lambda_\mathrm{tan}(I_d-ee^\top)
+\lambda_\mathrm{rad} ee^\top,
\]
with \(e=x/|x|\) for \(x\neq 0\), \(I_d\) the \(d\times d\) identity matrix, and
\begin{equation}\label{eq:eigenvalues}
\lambda_\mathrm{tan}:=\frac{\sqrt{\psi(|x|^2)}}{|x|}
\in[\sqrt{a},\sqrt{b}]
\quad\text{and}\quad
\lambda_\mathrm{rad}:=\frac{|x|\psi'(|x|^2)}{\sqrt{\psi(|x|^2)}}
\in\left[\frac{a}{\sqrt{b}},\frac{b}{\sqrt{a}}\right]
\end{equation}
the corresponding eigenvalues (and by symmetry of \(DT\) also the singular values), \(\lambda_\mathrm{tan}\) being of multiplicity \(d-1\). 
Since \(\psi(0)=0\), \(\psi'\) is continuous at zero and \(\psi'(0)>0\), we further have 
\(DT(x)\to\sqrt{\psi'(0)}I_d\) and
\(|T(x)-\sqrt{\psi'(0)}x|/|x|
=|\sqrt{\psi(|x|^2)/|x|^2}-\sqrt{\psi'(0)}|
\to 0\) as \(|x|\to 0\), implying that \(DT\) is continuous at zero. Hence, \(T\) is a global \(C^1\) diffeomorphism, with the inverse \(S(T(x))=x\) satisfying 
\(\Vert DS(T(x))\Vert_{\mathrm{op}}
=\Vert (DT(x))^{-1}\Vert_{\mathrm{op}}
\leq \sqrt{b}/a\)
and hence being globally Lipschitz with constant \(L_S:=\sqrt{b}/a\).
Now consider the pushforward measure 
\[
T_{\#}\nu(dy)
\propto\exp\left\{
-\left(\Xi_0(0)|y|^2
-\log|\det DS(y)|
\right)
\right\}\,dy.
\]
Since \(|\det DT(x)|=\lambda_\mathrm{rad}\lambda_\mathrm{tan}^{d-1}\) and, given the bounds in~\eqref{eq:eigenvalues},
\[
\operatorname{osc} (-\log |\det DS(T(x))|)
=\operatorname{osc} (-\log |\det DT(x)^{-1}|)
\leq\frac{d+2}{2}\log \left(
\frac{b}{a}
\right)
<\infty,
\]
we get that \(T_{\#}\nu(dy)\) is a bounded perturbation of the Gaussian measure with density proportional to \(\exp\{-\Xi_0(0)|y|^2\}\), for which the Log-Sobolev inequality holds with constant \((\Xi_0(0))^{-1}\). By the Holley--Stroock perturbation lemma it then follows that \(T_{\#}\nu(dy)\) satisfies the Log-Sobolev inequality with constant 
\(C_{T_{\#}\nu}:=(\Xi_0(0))^{-1}(b/a)^{(d+2)/2}\). 

It remains to transfer back from \(T_{\#}\nu\) to \(\nu\). For a test function \(f\) on the original space, setting \(\varphi(y):=f(S(y))\), we get
\begin{multline*}
    \Ent_\nu(f^2)
    =\Ent_{T_{\#}\nu}(\varphi^2)
    \leq C_{T_{\#}\nu}
    \int_{\R^d} 
    |D(S(y))^\top \nabla f(S(y))|^2
    \,T_{\#}\nu(dy)\\
    \leq L_S^2 C_{T_{\#}\nu}
    \int_{\R^d}
    |\nabla f(S(y))|^2
    \,T_{\#}\nu(dy)
    =\frac{b}{a^2}C_{T_{\#}\nu}
    \int_{\R^d}|\nabla f(x)|^2\,\nu(dx).
\end{multline*}
Combining the results yields the claim.

\subsection{Proof of Lemma~\ref{le:Taylor}}
From the ODE given in~\eqref{eq:candidate-profile} alongside the fact that 
\(u\Xi_0(u)\in C^{m-1,\gamma}([0,Q(0)])\) by Assumption~\ref{as:coefficient} it immediately follows that \(Q\in C^{m,\gamma}_\mathrm{loc}([0,\infty))\). Hence, \(T_{r_0,m}\) is well-defined. For the bound~\eqref{eq:Taylor}, denote 
\(\bar{\pi}(r)=Q(\psi(r^2))\)
and consider
\begin{equation}\label{eq:Taylor-aux}
    |\bar{\pi}(r)-T_{r_0,m}(r)|
    \leq\frac{1}{(m-1)!}
    \int_{r_0}^r
    (r-t)^{m-1}
    |\bar{\pi}^{(m)}(t)
    -\bar{\pi}^{(m)}(r_0)|
    \,dt.
\end{equation}
By the chain rule, one can decompose
\begin{multline}\label{eq:pi-decomp-aux}
\bar{\pi}^{(m)}(t)-\bar{\pi}^{(m)}(r_0)
=\sum_{\ell=1}^m\left(
Q^{(\ell)}(\psi(t^2))-Q^{(\ell)}(\psi(r_0^2))
\right)
B_\ell(t)\\
+\sum_{\ell=1}^m Q^{(\ell)}(\psi(r_0^2))
\left(
B_\ell(t)-B_\ell(r_0)
\right),
\end{multline}
where \(B_\ell\) is a finite sum of products of derivatives of \(\psi(r^2)\), i.e., the product of polynomial terms in \(r\) and derivatives of \(\psi\). By Assumption~\ref{as:potential}, there exist some constant \(C_B,M_B>0\) such that
\[
\sup_{I_{r_0}} |B_\ell|
+\sup_{r,r'\in I_{r_0},\,r\neq r'}
\frac{|B_\ell(r)-B_\ell(r')|}{|r-r'|^\gamma}
\leq C_B (1+r_0)^{M_B},
\quad I_{r_0}:=[r_0, r_0+(m+1)h];
\]
e.g., one can take 
\(M_B:=m(2M_\psi+m+\gamma)\). For the higher derivatives of \(Q\), defining auxiliary functions
\[
G_1(u):=-\Xi_0(u),
\quad G_{\ell+1}(u):=-\Xi_0(u)\left(
G_\ell(u)+uG'_\ell(u)
\right),
\quad 1\leq \ell< m,
\quad u\in[0,Q(0)],
\]
and noting that \(G_\ell\in C^{m-\ell,\gamma}([0,Q(0)])\) and hence every \(G_j\) is bounded on \([0,Q(0)]\), one can observe that
\(
Q^{(\ell)}(v)
=Q(v)G_\ell(Q(v))
\)
for all \(v\geq 0\).
Hence, using~\eqref{eq:pi-Gauss1}, it follows that
\begin{equation}\label{eq:Q-ell}
|Q^{(\ell)}(v)|
\leq \Vert G_\ell\Vert_{\infty,[0,Q(0)]}
Q(v)
\leq \Vert G_\ell\Vert_{\infty,[0,Q(0)]}
Q(0)e^{-\kappa v},
\quad\forall\,v\geq0,
\end{equation}
which implies 
\(
|Q^{(\ell)}(\psi(r_0^2))|
\leq \Vert G_\ell\Vert_{\infty,[0,Q(0)]}
Q(0)e^{-\kappa \psi(r_0^2)}.
\)
For the derivative difference, since \(G_m\in C^{\gamma}([0,Q(0)])\), one obtains
\begin{multline*}
|Q^{(m)}(v)-Q^{(m)}(v')|
\leq |(Q(v)-Q(v'))G_m(Q(v))|
+|Q(v')(G_m(Q(v))-G_m(Q(v')))|\\
\leq C_0 H_{\Xi_0} Q(0)|v-v'|e^{-\kappa \min\{v,v'\}}
+C_1Q(0)(H_{\Xi_0}Q(0))^{\gamma}|v-v'|^\gamma
e^{-\kappa(\gamma+1)\min\{v,v'\}}\\
\leq C_2|v-v'|^\gamma e^{-\kappa\min\{v,v'\}}
\end{multline*}
for all \(v,v'\geq 0\) such that \(|v-v'|\leq 1\)
and some \(C_0,C_1,C_2>0\); the same bound for the difference of \(\ell\)-order derivatives, \(\ell<m\), follows by integrating 
\(Q^{(\ell+1)}\). In case \(|v-v'|>1\), one can again use~\eqref{eq:Q-ell} to get
\begin{multline*}
|Q^{(\ell)}(v)-Q^{(\ell)}(v')|
\leq 2\Vert G_\ell\Vert_{\infty,[0,Q(0)]}
Q(0)e^{-\kappa \min\{v,v'\}}\\
\leq 2\Vert G_\ell\Vert_{\infty,[0,Q(0)]}
Q(0)|v-v'|^\gamma e^{-\kappa \min\{v,v'\}}
\end{multline*}
for all \(1\leq\ell\leq m\).
Plugging all the bounds into~\eqref{eq:pi-decomp-aux} and using that \(\psi(r_0^2)\geq ar_0^2\) and
\(
|\psi(t^2)-\psi(r_0^2)|
\leq 2b(r_0+m+1)|t-r_0|
\)
on \(I_{r_0}\), we then get
\[
|\bar{\pi}^{(m)}(t)-\bar{\pi}^{(m)}(r_0)|
\leq C_3(1+r_0)^M |t-r_0|^\gamma e^{-\kappa ar_0^2}
\]
for some \(C_3>0\), from which
\[
|\bar{\pi}(r)-T_{r_0,m}(r)|
\leq C_\mathrm{Tay}(1+r_0)^M |r-r_0|^{m+\gamma} 
e^{-\kappa ar_0^2}
\]
for some constant \(C_\mathrm{Tay}>0\) depending on \(m\), \(\gamma\), \(a\), \(b\), \(\kappa\), \(C_\psi\), \(M_\psi\), \(Q(0)\) and \(H_{\Xi_0}\), and \(M\) depending on \(\gamma\), \(m\) and \(M_\psi\). Since on \(I_{r_0}\) it holds that \(|r-r_0|\leq(m+1)h\), and by definition \(s=m+\gamma\) (see Assumption~\ref{as:potential}), enlarging 
\(C_\mathrm{Tay}\), this yields~\eqref{eq:Taylor}. Observing that~\eqref{eq:Q-ell} implies 
\(\Vert Q^{(\ell)}\Vert_\infty
\leq Q(0)\Vert G_\ell\Vert_{\infty,[0,Q(0)]}<\infty\)
for all \(1\leq \ell\leq m\),
and that
the derivative difference estimate yields the bounded
\(C^\gamma([0,\infty))\)-norm of \(Q^{(m)}\), we also conclude the global regularity of \(Q\).

\subsection{Proof of Lemma~\ref{lem:bias}}
Using the bound~\eqref{eq:Q_h-error} alongside Assumptions~\ref{as:potential} and~\ref{as:coefficient}, we then get
\begin{multline*}
    |\nabla\Psi(x)|^2 
    |\Xi_0(\mathcal{R}_h \pi(x))
    -\Xi_0(\pi(x))|^2
    \leq 4L_{\Xi_0}^2(\psi'(|x|^2))^2|x|^2
    |\mathcal{Q}_h \pi(x)-\pi(x)|^2\\
    \leq 4C_\mathrm{Tay}^2L_{\Xi_0}^2b^2(1+A_{d,m})^2
    (1+r_0)^{2M} e^{-2\kappa ar_0^2}|x|^2 h^{2s}.
\end{multline*}
Since \(|x|\in [jh,(j+1)h)\) with \(jh=r_0\) and \(h\leq 1\), and
\(
\sup_{r_0\geq 0} (1+r_0)^{2(M+1)} e^{-2\kappa ar_0^2}
\leq \exp\left\{
\frac{(M+1)^2}{2\kappa a}
\right\}
<\infty,
\)
the claim follows.

\subsection{Proof of Theorem~\ref{th:occupancy}}
Fix some \(k\in\{1,\dots,m+1\}\) and 
\(\ell\in\{0,\dots,k-1\}\), and consider the cells \(\{C_{\ell+jk,k}\}_{j\geq 0}\); 
if \(\ell>0\), add the initial ball 
\(C_{0,\ell}=\{x\in\R^d\colon 0\leq |x|<\ell h\}\) to the above collection. 
Since their radius intervals \([\ell h, (\ell+k)h)\), \([(\ell+k)h,(\ell+2k)h),\dots\) are consecutive, they define a partition \(\mathcal{P}^{k,\ell}\) of \(\R^d\); 
if \(k=1\) and \(\ell=0\), its cells are exactly the spatial annuli corresponding to the base radius cells \(J_j\). 
Every reconstruction annulus \(C_{j,k}\) belongs to the partition with \(\ell=j\mod k\), and there are consequently \(\sum_{k=1}^{m+1}k=(m+1)(m+2)/2\) such partitions. 
For a given spatial annulus \(B\in\mathcal{P}^{k,\ell}\),
define 
\[
P_B:=\int_B \pi(x)\,dx,
\quad r_B:=\frac{P_B}{v_B},
\quad w_B:=1+\sup_B |x|^2,
\]
where \(v_B\) is the exact volume of \(B\), and for its multinomial counts 
\(\zeta_B:=\#\{i\colon \widetilde{X}_i\in B\}\), 
define
\[
\mathcal{S}_\mathcal{P}^{k,\ell}
:=\sum_{B\in\mathcal{P}_{k,\ell}}
\zeta_B w_B\left|
\Clip\left(
\frac{(\zeta_B-1)_+}{(N-1)v_B}
\right)
-r_B
\right|^2.
\]
Denote by \(r_-\) and \(r_+\) the lower and upper bounds for the radius interval of \(B\), respectively. 
Our proof of the occupancy bound~\eqref{eq:occupancy} essentially follows the same ideas as in Theorem A.1 in~\cite{BM2026-chaos}. 
Consider first a finite set \(\mathcal{B}\) of size \(M\). 
For a given cell \(B_j\) of this set, let \(\zeta_j\) be the corresponding cell count and \(F_j\colon\{0,1,\dots,N\}\to(0,\infty)\) be a positive function of the latter. By the negative association of multinomial counts, if \(F_j\) are all nonincreasing or all nondecreasing,
\[
\E\left[ 
F_1(\zeta_1)\E\left[ 
\prod_{j=2}^M F_j(\zeta_j)\Bigr|
\zeta_1
\right]
\right]
= 
\E\prod_{j=1}^M F_j(\zeta_j)
\le\prod_{j=1}^M\E F_j(\zeta_j).
\]
Denote by \(Z_j\), \(U_j\) and \(D_j\) the values \(Z\), \(U\) and \(D\), respectively, as defined in Lemmas~\ref{lem:log-Z} and~\ref{lem:log-U-D}, corresponding to the cell \(B_j\). Since \(U_j\) are all nondecreasing and \(D_j\) all nonincreasing, it holds for
\(S^\mathcal{B}:=\sum_{j=1}^M Z_j(\zeta_j)\), 
by the Cauchy-Schwarz inequality and given the estimates \(Z_j\leq U_j+D_j\), \eqref{eq:log-U} and~\eqref{eq:log-D},
\begin{multline*}
\log \E[\exp\{\theta S^\mathcal{B}\}]
\leq \frac{1}{2}\sum_{j=1}^M\left(
\log \E[\exp\{2\theta U_j(\zeta_j)\}]
+\log\E[\exp\{2\theta D_j(\zeta_j)\}]
\right)\\
\leq C_2\theta\sum_{j=1}^M 
(r_{B_j}^\rho+r_{B_j}),
\end{multline*}
provided that \(2\theta\leq\theta_0\) with some \(\theta_0\) and \(C_2\) possibly depending on \(a,b,d,\kappa,K,m,R\). Since for any \(\alpha>0\)
\begin{multline*}
\sum_{j=1}^M r_{B_j}^\alpha
\leq (bK/\pi)^{\alpha d/2} \sum_{j=1}^M
e^{-\alpha\kappa a r_{-,j}^2}
\leq (bK/\pi)^{\alpha d/2}\left(
1+
\sum_{j=0}^\infty e^{-\alpha\kappa a ((\ell+jk)h)^2}
\right)\\
\leq (bK/\pi)^{\alpha d/2}
\left(1+\frac{1}{kh}\int_0^\infty e^{-\alpha\kappa a u^2}\,du\right)
\leq (bK/\pi)^{\alpha d/2}\left(2+\frac{\sqrt{\pi}}{2kh\sqrt{\alpha\kappa a}}
\right)
\leq C/h
\end{multline*}
with some constant \(C>0\), 
where \(r_{-,j}\) is the lower bound of the radius interval of \(B_j\), we conclude 
\begin{equation}\label{eq:S-bound-h}
\log \E[\exp\{\theta S^\mathcal{B}\}]
\leq C_2\frac{\theta}{h}.
\end{equation}
with possibly enlarged \(C_2\) inheriting the same parameter dependence.
Increasing \(\mathcal{B}\) to \(\mathcal{P}^{k,\ell}\), since \(Z_j\geq 0\) and hence the corresponding sum increases, we obtain the same bound for the entire partition by monotone convergence. 

At the same time, denoting by \(B(\widetilde{X}_i)\) the cell containing \(\widetilde{X}_i\) and recalling that each cell has radius width at most \((m+1)h\leq m+1\), one further observes that
\[
\mathcal{S}_{\mathcal{P}}^{k,\ell}
\leq R^2 \sum_{B\in\mathcal{P}^{k,\ell}}
\zeta_B w_B
=R^2\sum_{i=1}^N w_{B(\widetilde{X}_i)}
\leq R^2 \sum_{i=1}^N
(1+(|\widetilde{X}_i|+m+1)^2)
\leq C(m)R^2\sum_{i=1}^N (1+|\widetilde{X}_i|^2).
\]
Hence, by independence under the product law, 
\[
\E_{\pi^{\otimes N}} [\exp\{\theta \mathcal{S}_{\mathcal{P}}^{k,\ell}\}]
\leq \left(
\E_\pi[ 
\exp\{C(m)R^2\theta(1+|\widetilde{X}_1|^2)\}
]
\right)^N,
\]
and, using \(e^z-1\leq ze^z\) and 
\(\log(1+z)\leq z\), it holds for all \(0\leq\theta\leq\theta_*\) with \(\theta_*\) small enough
\begin{multline*}
\log\E_\pi[\exp\{C(m)R^2\theta(1+|\widetilde{X}_1|^2)\}]
\leq C(m)R^2\theta
\E_\pi\left[(1+|\widetilde{X}_1|^2)
\exp\{ 
C(m)R^2\theta_*(1+|\widetilde{X}_1|^2)
\}\right]\\
\leq C_3\theta
\end{multline*}
with \(C_3\) depending on \(a,b,d,\kappa,K,m,R\);
given~\eqref{eq:pi-Gauss2}, it is sufficient that 
\(\theta_*< \kappa a/(C(m)R^2)\).
Combining this with~\eqref{eq:S-bound-h}, we get
\begin{equation}\label{eq:1part-bound}
\log\E[\exp\{\theta\mathcal{S}_\mathcal{P}^{k,\ell}\}]
\leq C_3\theta\min\{h^{-1},N\}
\end{equation}
for possibly enlarged \(C_3\).

Finally, we transfer the bound for a single partition to the full reconstruction. For a given cell \(B\), denote \(e_B:=\Clip((\zeta_B-1)_+/((N-1)v_B))-r_B\). For each observation \(x_i\) such that \(|x_i|\in J_j\) it holds, 
by the Cauchy-Schwarz inequality and using~\eqref{eq:Adm-bound},
\[
|R_i^{N,h}(x)
-\mathcal{R}_h \pi(x_i)|^2
\leq \left|
\sum_{k=1}^{m+1}
a_{j,k}\left(
\frac{|x_i|-jh}{h}
\right)
e_{C_{j,k}}
\right|^2
\leq A_{d,m}^2 \sum_{k=1}^{m+1}
|e_{C_{j,k}}|^2.
\]
From this, multiplying by \(1+|x_i|^2\leq w_B\),
\[
S_h(X)
\leq A_{d,m}^2 \sum_{k,\ell} 
\sum_{B\in \mathcal{P}_{k,\ell}}
\sum_{i\colon x_i\in B}
(1+|x_i|^2)e_B^2
\leq A_{d,m}^2 \sum_{k,\ell} 
\sum_{B\in \mathcal{P}_{k,\ell}}
\zeta_B w_B e_B^2
=A_{d,m}^2 \sum_{k,\ell} \mathcal{S}_{\mathcal{P}}^{k,\ell},
\]
yielding
\[
\E_{\pi^{\otimes N}}[\exp\{\theta S_h(\widetilde{X})\}]
\leq \E_{\pi^{\otimes N}}\left[ 
\prod_{k,\ell} 
\exp\{\theta A_{d,m}^2 \mathcal{S}_{\mathcal{P}}^{k,\ell}\}
\right]
\leq \prod_{k,\ell} \left(
\E_{\pi^{\otimes N}}[
\exp\{\theta A_{d,m}^2 \mathcal{S}_{\mathcal{P}}^{k,\ell}G\}
]
\right)^{1/G}
\]
for \(G:=(m+1)(m+2)/2\). By~\eqref{eq:1part-bound}, if 
\(
\theta_\mathrm{rec}\leq 
\min\{\theta_0/2,\theta_*\}/(A_{d,m}^2G)
\), one concludes the claim.

\subsection{Proof of Proposition~\ref{prop:Dq-init}}
First note that, if the initial density is \(\pi\), then trivially \(D_q(\pi\Vert\pi)=0\) for any \(q\neq 1\). For other admissible initial laws,
by Assumption~\ref{as:initial} and the tail comparison~\eqref{eq:tailcomparison}, 
\begin{multline*}
D_q(p_0\Vert\pi)
\leq \frac{1}{q-1}\log\left(
c_{\mathrm{in}}^q \pi(0)^{1-q}
e^{
(q-1)L_{\Xi_0} \pi(0)/\kappa
}
\int_{\R^d}
\exp\left\{
-\left(
qb_{\mathrm{in}}
-(q-1)\Xi_0(0)b
\right)|x|^2
\right\}
\,dx
\right)\\
=\frac{1}{q-1}\log\left(
c_{\mathrm{in}}^q \pi(0)^{1-q}
e^{
(q-1)L_{\Xi_0} \pi(0)/\kappa
}
\frac{\pi^{d/2}}{(qb_\mathrm{in}-(q-1)\Xi_0(0)b)^{d/2}}
\right)
\end{multline*}
for any \(q>1\), provided that \(\Xi_0(0)b\leq b_{\mathrm{in}}\), and for \(q<\Xi_0(0)b/(\Xi_0(0)b-b_{\mathrm{in}})\) otherwise. 
Since the latter upper bound is strictly greater than \(1\), one can always choose some \(q\in(1,2)\) ensuring \(D_q(p_0\Vert\pi)\) is finite.

\subsection{Proof of Theorem~\ref{thm:chaos}}
The main idea of the proof is to estimate the R\'enyi divergence \(F(t):=D_q(P_t^N\Vert \pi^{\otimes N})\) by separating the effects of the initial law and that of density reconstruction. To this end, we compare the particle system~\eqref{eq:particles} having the drift 
\(b_i^{N,h}(x)=-\XiT(R_i^{N,h}(x))\nabla\Psi(x_i)\) 
with the particle system
\[
d\widetilde{X}_t^{i,N}
=-\Xi_0(\pi(\widetilde{X}_t^{i,N}))
\nabla\Psi(\widetilde{X}_t^{i,N})\,dt
+\sqrt{2}\,d\widetilde{W}_t^i,
\quad \widetilde{{X}}_0\sim \pi^{\otimes N},
\]
having the drift \(b_i^\pi(x_i):=-\Xi_0(\pi(x_i))
\nabla\Psi(x_i)=\nabla\log \pi(x_i)\)
and starting from the stationary distribution \(\pi^{\otimes N}\), so that its law remains stationary. As before, \(\widetilde{W}^1,\dots, \widetilde{W}^N\) are Brownian motions independent of \(\widetilde{X}_0\).

We first restrict the space to the cubes 
\(D_H:=(-H,H)^{dN}\) with some \(H>0\) such that \(P_0^N(D_H)>0\); the limit will follow by letting \(H\to\infty\). 
Denote by 
\(P_t^{N,H}(A)=\mathbb{P}({X}_t^N\in A,\,t<\tau_H^X)\)
with 
\(\tau_H^X:=\inf\{t\geq 0\colon {X}_t^N\notin D_H\}\)
the corresponding killed subprobability measure, \(A\) being a Borel set. Let \(\Pi_N\) be the measure corresponding to \(p_\pi=\pi^{\otimes N}\), and let 
\(f_t^H:=dP_t^{N,H}/d\Pi_N\). The corresponding R\'enyi divergence is given by 
\[ 
F_H(t)=D_q(P_t^{N,H}\Vert \pi^{\otimes N})
=\frac{1}{q-1}\log Z_H(t),
\quad Z_H(t):=\int_{D_H} (f_t^H(x))^q\,d\Pi_N(x).
\]
Lemma~\ref{lem:Z-R-deriv} guarantees that 
\(Z_H\) is strictly positive and absolutely continuous, and gives an explicit expression for its derivative. Using these results, it follows that
\[
F_H'(t)
=\frac{1}{q-1}\frac{Z_H'(t)}{Z_H(t)}
=q\int_{\{f_t^H>0\}}
\left(
-|\nabla \log f_t^H|^2
+u\cdot\nabla \log f_t^H
\right)\,d\nu^H_t,
\]
where \(u_i({x})
=b_i^{N,h}({x})-b_i^\pi(x_i)\)
and \(d\nu_t^H=((f_t^H)^q/Z_H(t))\,d\Pi_N\). Decomposing further 
\(u_i({x})=A_i({x})
+B_i({x})\)
with 
\[A_i({x}):=
-\left(
\Xi_0(R_i^{N,h}({x}))
-\Xi_0(R_h \pi(x_i))
\right)\nabla\Psi(x_i)
\]
and
\[
B_i({x}):=
-\left(
\Xi_0(R_h \pi(x_i))
-\Xi_0(\pi(x_i))
\right)\nabla\Psi(x_i),
\]
we then get, by the Cauchy-Schwarz inequality,
\begin{multline}\label{eq:F-prime-aux}
    F_H'(t)
    =q\int_{\{f_t^H>0\}}
    \left(
    -|\nabla \log f_t^H|^2
    +(A+B)\cdot\nabla\log f_t^H
    \right)\,d\nu_t^H\\
    \leq -q\int_{\{f_t^H>0\}}
    |\nabla \log f_t^H|^2\,d\nu_t^H
    +q
    \left(
    \int_{\{f_t^H>0\}}
    |\nabla \log f_t^H|^2\,d\nu_t^H
    \right)^{1/2}\\
    \times \left[ 
    \left(
    \int_{\{f_t^H>0\}}
    |A|^2\,d\nu_t^H
    \right)^{1/2}
    +\left(
    \int_{\{f_t^H>0\}}
    |B|^2\,d\nu_t^H
    \right)^{1/2}
    \right].
\end{multline}
By Assumptions~\ref{as:potential} and~\ref{as:coefficient},
\[
\int_{\{f_t^H>0\}}
|A|^2\,d\nu_t^H
\leq 4b^2 L_{\Xi_0}^2 
\int_{\{f_t^H>0\}}
S_h({x})\,d\nu_t^H
=4b^2 L_{\Xi_0}^2 
\E_{\nu_t^H}[S_h ({V})],
\]
where \({V}\sim \nu_t^H\) and \(S_h\) is defined as~\eqref{eq:S-h-def}. The Donsker-Varadhan variational inequality alongside Theorem~\ref{th:occupancy} and Lemma~\ref{lem:KL-comparison} then yield, for any 
\(0\leq\theta\leq\theta_{\mathrm{rec}}\),
\begin{multline*}
    \theta \E_{\nu_t^H}[S_h ({V})]
    \leq \log\E_{\Pi_N}
    [\exp\{\theta S_h(\widetilde{{X}}^N)\}]
    +\KL(\nu_t^H\Vert \Pi_N)\\
    \leq C_{\mathrm{occ}}\theta\min\{N,h^{-1}\}
    +\frac{C_\pi q^2}{4}
    \int_{\{f_t^H>0\}} 
    |\nabla \log f_t^H|^2\,d\nu_t^H,
\end{multline*}
from which 
\[
\int_{\{f_t^H>0\}}
|A|^2\,d\nu_t^H
\leq 4b^2 L_{\Xi_0}^2 
C_{\mathrm{occ}}\min\{N,h^{-1}\}
+\frac{b^2 L_{\Xi_0}^2 q^2 C_\pi}{\theta_{\mathrm{rec}}}
\int_{\{f_t^H>0\}} 
    |\nabla \log f_t^H|^2\,d\nu_t^H.
\]
For the \(B\)-term, by the bias estimate~\eqref{eq:bias}, it holds that
\(
\int_{\{f_t^H>0\}}
|B|^2\,d\nu_t^H
\leq C_{\mathrm{bias}} h^{2s} N
\).

Plugging the estimates back in~\eqref{eq:F-prime-aux}, we get
\begin{multline*}
    F'_H(t)
    \leq -q\varepsilon_q 
    \int_{\{f_t^H>0\}} 
    |\nabla \log f_t^H|^2\,d\nu_t^H
    +q\left(
    2bL_{\Xi_0}\sqrt{
    C_{\mathrm{occ}}\min\{N,h^{-1}\}
    }
    +\sqrt{C_{\mathrm{bias}}N}h^s
    \right)\\
    \times
    \left(
    \int_{\{f_t^H>0\}} 
    |\nabla \log f_t^H|^2\,d\nu_t^H
    \right)^{1/2},
\end{multline*}
where \(\varepsilon_q=1-bqL_{\Xi_0}\sqrt{C_\pi/\theta_{\mathrm{rec}}}>0\) by theorem assumptions,
which by Young's inequality can be simplified to
\begin{equation*}
    F'_H(t)
    \leq -\frac{q\varepsilon_q}{2}
    \int_{\{f_t^H>0\}} 
    |\nabla \log f_t^H|^2\,d\nu_t^H
    +q\frac{(2bL_{\Xi_0})^2 C_\mathrm{occ}\min\{N,h^{-1}\}
    +C_\mathrm{bias}N h^{2s}}{\varepsilon_q}.
\end{equation*}
Since from Lemma~\ref{lem:KL-comparison} it follows that 
\(\int_{\{f_t^H>0\}}|\nabla \log f_t^H|^2\,d\nu^H\geq 4F_H/(C_\pi q^2)\), the above can be rewritten as
\begin{equation}\label{eq:F-prime-aux2}
    F'_H(t)
    \leq -\lambda_q
    F_H(t)
    +q\frac{(2bL_{\Xi_0})^2 C_\mathrm{occ}\min\{N,h^{-1}\}
    +C_\mathrm{bias}N h^{2s}}{\varepsilon_q}
\end{equation}
with \(\lambda_q=2\varepsilon_q/(qC_\pi)\).

Observe that at time zero,
\begin{multline*}
Z_H(0)
=\int_{D_H} \prod_{i=1}^N
\left(
\frac{p_0(x_i)}{\pi(x_i)}
\right)^q\,d\Pi_N(x)
\leq
\int_{\R^{dN}} \prod_{i=1}^N
\left(
\frac{p_0(x_i)}{\pi(x_i)}
\right)^q\,d\Pi_N(x)\\
=\left(
\int_{\R^d}
\left(
\frac{p_0(x)}{\pi(x)}
\right)^q\pi(x)\,dx
\right)^N,
\end{multline*}
implying that \(F_H(0)\leq ND_q(p_0\Vert\pi)\). Therefore, multiplying both sides in~\eqref{eq:F-prime-aux2} by 
\(e^{\lambda_q t}\) and integrating in time, we come to
\[
    F_H(t)
    \leq e^{-\lambda_q t}
    ND_q(p_0\Vert\pi)
    +\frac{q^2 C_\pi}{2\varepsilon_q^2}\left(
    1-e^{-\lambda_q t}
    \right)
    \left(
    (2bL_{\Xi_0})^2 C_\mathrm{occ}\min\{N,h^{-1}\}
    +C_\mathrm{bias}N h^{2s}
    \right).
\]

Now observe that the right-hand side of the above bound is independent of \(H\). 
For any \(t\) fixed, by non-explosion of the solution, \(\mathbbm{1}\{t<\tau_H^X\}\to 1\) along the cubes, and 
\(P_t^{N,H}\to P_t^N\) as \(H\to\infty\). Their densities relative to \(\Pi_N\) can be chosen increasing a.e.,  their limit is \(dP_t^N/d\Pi_N\), and \(Z_H(t)\to Z(t)\) by monotone convergence. By the uniform bound, \(Z(t)\) is finite, and one passes \(F_H(t)\to F(t)\), yielding the claim.

\subsection{Proof of Corollary~\ref{cor:chaos}}
Form \(\lfloor N/k\rfloor\) disjoint blocks of size \(k\). By superadditivity of the relative entropy, and since exchangeability makes the marginals identical,
\[
\left\lfloor\frac{N}{k}\right\rfloor
\KL(P_{t}^{N,k}\Vert\pi^{\otimes k})
\leq \KL(P_t^N\Vert \pi^{\otimes N})
\leq D_q(P_t^N\Vert \pi^{\otimes N}),
\]
which, since \(1/\lfloor N/k\rfloor \leq 2k/N\) and by Theorem~\ref{thm:chaos}, implies
\[
\KL(P_{t}^{N,k}\Vert\pi^{\otimes k})
\leq 2ke^{-\lambda_q t}D_q(p_0\Vert\pi)
+\frac{kq^2 C_\pi}{\varepsilon_q^2N}
\left(
C_{\mathrm{occ}}
        (2bL_{\Xi_0})^2
        \min\{N,h^{-1}\}
        +C_{\mathrm{bias}}Nh^{2s}
        \right). 
\]
The choice \(h_N=N^{-1/(2s+1)}\) balances the last two summands. If \(T_N=C_T\log N\), for the remaining summand it holds that
\[
e^{-\lambda_q T_N}
=N^{-\lambda_q C_T}
\leq N^{-2s/(2s+1)},
\]
provided that \(\lambda_q C_T\geq 2s/(2s+1)\). 

\section{Auxiliary results}\label{sec:aux}
\begin{lemma}\label{lem:M-matrix}
    The matrix \(M_j\) defined in~\eqref{eq:M} is invertible for any \(j\geq 0\), and~\eqref{eq:Adm-bound} holds.
\end{lemma}
\begin{proof}
    Observe that the equality \(M_j c=0\) with \(c=(c_0,\dots,c_m)\in\R^{m+1}\) implies 
\(\mathsf{P}\equiv 0\). Indeed, since this is only the case if
\[
I_k:=\int_0^k\mathsf P(v)(j+v)^{d-1}\,dv=0,
\qquad k=1,\ldots,m+1,
\]
setting \(I_0=0\) and subtracting consecutive identities, we obtain
\[
\int_{k-1}^k\mathsf P(v)(j+v)^{d-1}\,dv=0,
\qquad k=1,\ldots,m+1.
\]
The weight is strictly positive in each open interval \((k-1,k)\), so unless \(\mathsf P\equiv0\), the polynomial has a root in each of these \(m+1\) disjoint intervals, contradicting \(\deg\mathsf P\le m\). Thus every \(M_j\), including \(M_0\), is invertible.

Now, for any \(j\ge1\), the moment matrix can be represented as 
\[
M_j=\widetilde M(1/j),
\qquad
\widetilde{M}(t)
=
\widetilde M(t;k,n)
:=
\frac{\int_0^k v^n(1+tv)^{d-1}\,dv}
{\int_0^k(1+tv)^{d-1}\,dv},
\quad t\in[0,1].
\]
The entries depend continuously on \(t\), and the preceding root argument proves invertibility for every \(t\in[0,1]\), including \(t=0\). Therefore \(\widetilde M(t)^{-1}\) is continuous and bounded on this compact interval, which yields, for every \(j\ge0\) and \(u\in[0,1]\),
\[
\sup_{j,u}\sum_{k=1}^{m+1} |a_{j,k}(u)|
\leq \sup_{j,u}\sum_{k=1}^{m+1}\sum_{n=0}^m
u^n\bigl|(M_j^{-1})_{nk}\bigr|
\leq \sup_{j\ge0}
\sum_{n=0}^m\sum_{k=1}^{m+1}
\bigl|(M_j^{-1})_{nk}\bigr|
= A_{d,m}<\infty.
\]
\end{proof}

\begin{lemma}\label{lem:I-lambda}
    Let \(I_\lambda(k):=k\log(k/\lambda)-k+\lambda\),
\(k=0,1,\dots,N\)
with \(\lambda:=(N-1)P_B\) and \(I_\lambda(0)=\lambda\), 
and let \(\zeta\sim\mathrm{Bin}(N,P_B)\). 
It holds that
\begin{equation}\label{eq:I-lambda-bound}
\E[(1+I_\lambda(\zeta))e^{\alpha_* I_\lambda(\zeta)}]
\leq C_{\alpha_*}
<\infty
\end{equation}
for any \(\alpha_*<1\).
\end{lemma}
\begin{proof}
First note that, for \(k=0\),
\[
\mathbb{P}(\zeta=0)
=(1-P_B)^N
\leq e^{-NP_B}
=e^{-I_{NP_B}(0)}.
\]
For all \(k\geq 1\), since \(\E[e^{t\zeta}]\leq\exp\{NP_B(e^t-1)\}\) for all \(t\in\R\), we have, by Markov's inequality with \(t=\log(k/(NP_B))\),
\begin{eqnarray*}
\mathbb{P}(\zeta\geq k)
&\leq&\exp\{-k\log(k/(NP_B))+k-NP_B\}
=\exp\{-I_{NP_B}(k)\},
\quad k\geq NP_B,\\
\mathbb{P}(\zeta\leq k)
&\leq& \exp\{-I_{NP_B}(k)\},
\hspace{6.8cm} k\leq NP_B.
\end{eqnarray*}
Since \(I_{NP_B}\) decreases up to \(NP_B\) and increases after, it follows that 
\(\mathbb{P}\{I_{NP_B}(\zeta)\geq u\}\leq 2 e^{-u}\) for any \(u\), and with \(f(u):=(1+u)e^{\alpha_* u}\) it holds
\[
\E[(1+I_{NP_B}(\zeta))e^{\alpha_*I_{NP_B}(\zeta)}]
=1+\int_0^\infty f'(u)
\mathbb{P}(I_{NP_B}(\zeta)>u)\,du
<\infty,
\]
provided \(\alpha_*<1\). Observing that 
\[
I_\lambda(\zeta)-I_{NP_B}(\zeta)
=\zeta\log\frac{N}{N-1}-P_B
\leq 2
\]
and hence
\[
(1+I_\lambda(\zeta))e^{\alpha_* I_\lambda(\zeta)}
\leq 
\begin{cases}
3e^{2\alpha_*}
(1+I_{NP_B}(\zeta))
e^{\alpha_* I_{NP_B}(\zeta)},& \alpha_*\geq 0,\\
3(1+I_{NP_B}(\zeta)),& \alpha_*<0,
\end{cases}
\]
we conclude~\eqref{eq:I-lambda-bound}. 
\end{proof}

\begin{lemma}\label{lem:log-Z}
    Let \(Z(k):=kw_B|z(k)-r_B|^2\) with 
    \(z(k):=\Clip(r_B(k-1)_+/\lambda)\). There exist constants \(0<\theta_0, C_1, \rho<\infty\) depending on \(a\), \(b\), \(d\), \(\kappa\), \(K\), \(m\), \(R\) such that for any 
    \(0<\theta\leq\theta_0\) it holds
\begin{equation}\label{eq:log-Z}
\log \E[ 
\exp\{\theta Z(\zeta)\}
] 
\leq\frac{\theta}{\theta_0}
\log\E[ 
\exp\{\theta_0 Z(\zeta)\}
] 
\leq C_1 \theta r_B^\rho
\end{equation}
\end{lemma}
\begin{proof}
By~\eqref{eq:pi-Gauss2}, it holds that
\(
r_B\leq (bK/\pi)^{d/2}e^{-\kappa a r_-^2},
\)
and, since \(r_+\leq r_-+m+1\), it follows that
\[
w_B
\leq 1+\frac{2}{\kappa a}
\log\left(
\frac{(bK/\pi)^{d/2}}{r_B}
\right)
+2(m+1)^2
\leq C(a,\kappa,m)\left(
1+\log\left(
\frac{(bK/\pi)^{d/2}}{r_B}
\right)
\right).
\]
Hence, by deterministic estimates of Lemma A.3 in~\cite{BM2026-chaos} applied with the count scale \((N-1)v_B\), density \(r_B\) and mean parameter \(\lambda=(N-1)P_B\), there exists \(r_0\in(0,1)\) such that, for \(r_B\leq r_0\),
\[
\begin{cases}
    Z(\zeta)
    \leq C_{\mathrm{est}}w_Br_B(1+I_\lambda(\zeta))&\text{on }
    \mathcal{A},\\
    Z(\zeta)\leq C_{\mathrm{est}}I_\lambda(\zeta)
    \quad \text{and}\quad 
    I_\lambda(\zeta)
    \geq c_{\mathrm{est}}(1+\log((bK/\pi)^{d/2}/r_B))&
    \text{on }\mathcal{A}^c,
\end{cases}
\]
with some \(c_{\mathrm{est}}, C_{\mathrm{est}}>0\), where \(\mathcal{A}:=\{r_B(\zeta-1)_+/\lambda \leq \sqrt{r_B}\}\).
Choosing \(\theta_0>0\) small enough so that the extra coefficients are no greater than \(1/4\), this, together with~\eqref{eq:I-lambda-bound}, yields
\[
\E[(e^{\theta_0 Z(\zeta)}-1)
\mathbbm{1}_{\mathcal{A}}]
\leq C w_Br_B\E[ 
(1+I_\lambda(\zeta))e^{I_\lambda(\zeta)/4}
] 
\leq C(a,\kappa,m,R)\sqrt{r_B}
\]
and
\begin{multline*}
\E[(e^{\theta_0 Z(\zeta)}-1)
\mathbbm{1}_{\mathcal{A}^c}]
\leq E\left[ 
e^{I_\lambda(\zeta)/4}
\mathbbm{1}\{
I_\lambda(\zeta)\geq c_{\mathrm{est}}(1+\log((bK/\pi)^{d/2}/r_B))
\}
\right]\\
\leq \exp\left\{
-c_{\mathrm{est}}(1+\log((bK/\pi)^{d/2}/r_B))/4
\right\}
\E[e^{I_\lambda(\zeta)/2}]
\leq C(b,d,K,R)r_B^{c_{\mathrm{est}}/4}
\end{multline*}
with some \(C(a,\kappa,m,R), C(b,d,K,R)>0\). Thus, using also the generic inequality \(\log(1+u)\leq u\),
\[
\log\E[ 
\exp\{\theta_0 Z(\zeta)\}
] 
\leq \E[\exp\{\theta_0 Z(\zeta)\} - 1]
\leq C(a,b,d,\kappa,K,m,R) r_B^\rho
\]
with \(\rho=\min\{1/2, c_{\mathrm{est}/4}\}>0\).

In the ``far-regime'' \(r_B\geq r_0>0\), since again by Lemma A.3 in~\cite{BM2026-chaos}, \(Z(\zeta)\leq C_{\mathrm{est}}(1+I_\lambda(\zeta))\), one can choose \(\theta_0\) such that \(C_{\mathrm{est}}\theta_0\leq 1/2\), from which 
\[
\log\E[ 
\exp\{\theta_0 Z(\zeta)\}
] 
\leq \log(e^{1/2}\E[\exp\{I_\lambda(\zeta)/2\}])
\leq C r_B^\rho
\]
with some \(C>0\). Observing also that 
\(
\log \E[ 
\exp\{\theta Z(\zeta)\}
] 
\)
is convex in \(\theta\) and is zero at zero, we conclude~\eqref{eq:log-Z}
with some (possibly enlarged) 
\(C(a,b,d,\kappa,K,m,R)>0\).
\end{proof}

\begin{lemma}\label{lem:log-U-D}
Define 
\[
U(k):=kw_B(z(k)-r_B)_+^2
\quad \text{and} \quad
D(k):=(\lambda+1)w_B(r_B-z(k))_+^2.
\]
There exist constants \(0<\theta_0,C_2<\infty\) depending on 
\(a\), \(b\), \(d\), \(\kappa\), \(K\), \(m\) and \(R\)
such that, for any \(0<\theta\leq\theta_0\),
\begin{equation}\label{eq:log-U}
\log \E[ 
\exp\{\theta U(\zeta)\}
] 
\leq C_2 \theta r_B^\rho
\end{equation}
and
\begin{equation}\label{eq:log-D}
\log \E[ 
\exp\{\theta D(\zeta)\}
] 
\leq C_2 \theta r_B.
\end{equation}
\end{lemma}
\begin{proof}
Since \(0\leq U(\zeta)\leq Z(\zeta)\), the estimate~\eqref{eq:log-Z} holds for \(U(\zeta)\) as well. As for \(D(k)\), observe that \(D(k)>0\) iff \(z(k)<r_B\), i.e., \(k<\lambda+1\), from which
\[
r_B-z(k)
=\frac{r_B}{\lambda}
(\lambda-(k-1)_+)
\leq \frac{r_B}{\lambda}(\lambda-k+1).
\]
In that case, if \(\lambda\geq 1\), since then \(\lambda+1\leq2\lambda\), it follows that 
\[
D(k)
\leq \frac{(\lambda+1)w_B r_B^2(\lambda-k+1)^2}{\lambda^2}
\leq \frac{2\lambda w_Br_B^2(2(\lambda-k)^2+2)}{\lambda^2}
\leq 4w_Br_B^2\left(
\frac{(k-\lambda)^2}{\lambda}+1
\right),
\]
and, since \(I_\lambda(\lambda)=I'_\lambda(\lambda)=0\) and by the Taylor's formula 
\[
I_\lambda(k)
=(k-\lambda)^2\int_0^1 \frac{1-u}{\lambda+u(k-\lambda)}\,du
\geq \frac{(k-\lambda)^2}{2(k+\lambda)}
\geq \frac{(k-\lambda)^2}{6\lambda},
\]
one further has \(D(k)\leq C w_B r_B^2(1+I_\lambda(k))\). If \(\lambda<1\), it immediately follows that \(D(k)\leq(\lambda+1)w_B r_B^2\leq 2w_B r_B^2\). Choosing \(\theta_0\) such that \(\theta_0 C \sup_B w_B r_B^2\leq 1/2\), we then get
\begin{multline*}
    \log\E[\exp
    \{\theta D(\zeta)
    \}]
    \leq \E[\exp
    \{\theta D(\zeta)
    \}-1]
    \leq C\theta w_B r_B^2 
e^{1/2}\E[(1+I_\lambda(\zeta))e^{I_\lambda(\zeta)/2}]\\
\leq C\theta 
r_B^2(1+\log((bK/\pi)^{d/2}/r_B))
\leq C\theta r_B
\end{multline*}
for any \(0<\theta\leq\theta_0\) with some enlarged constant \(C>0\).
\end{proof}

\begin{lemma}\label{lem:p-R-space}
Let \({X}_t^N\) be the particles following~\eqref{eq:particles}. The subprobability measure 
\(P_t^{N,H}(A)=\mathbb{P}({X}_t^N\in A,\,t<\tau_H^X)\) with \(A\) a Borel set and 
\(\tau_H^X:=\inf\{t\geq 0\colon {X}_t^N\notin D_H\}\), 
\(H>0\), has a density \(p_t^{H}\) such that \(p^H\in L^2(0,T;H_0^{1}(D_H))\cap C([0,T],L^2(D_H))\), where \(H_0^{1}\) is a zero-trace Sobolev space.
\end{lemma}
\begin{proof}
    The existence of density follows from the absolute continuity of the considered measure with respect to the Lebesgue one. Indeed, define 
    \[
    {Y}_t^N={Y}_0^N + \sqrt{2}{W}_t^N,
    \quad {Y}_0^N\sim p_0^{\otimes N},
    \]
    where \({W}^N\) is a standard Brownian motion independent of \({Y}_0^N\). Note that, conditional on \({Y}_0^N\), the vector \({Y}_t^N\) is normally distributed with mean \({Y}_0^N\) and covariance \(2tI_{dN}\). Define 
    \(\tau_H^Y:=\inf\{t\geq 0\colon {Y}_t^N\notin D_H\}\), and let
    \[
    \mathcal{E}_t^{H,Y}
    :=\exp\left\{
    \int_0^t \beta_s\cdot d{W}_s^N
    -\frac{1}{2}\int_0^t |\beta_s|^2\,ds
    \right\},
    \quad \beta_s:=\frac{1}{\sqrt{2}}
    \mathbbm{1}\{s<\tau_H^Y\}
    b^{N,h}({Y}_s^N).
    \]
    Since \(\beta_s\) is bounded on \(D_H\), there is a measure \(\mathbb{P}^{\mathrm{new}}_t\) with density \(\mathcal{E}_t^{H,Y}\) with respect to the previous measure \(\mathbb{P}^Y\), under which
    \[
    d{Y}_t^N
    =\mathbbm{1}\{t<\tau_H^Y\} b^{N,h}({Y}_t^N)\,dt
    +\sqrt{2}\,d\widetilde{{W}}_t^N,
    \]
    where 
    \(\widetilde{{W}}_t^N={W}_t^N-\int_0^t \beta_s\,ds\) is \(\mathbb{P}^{\mathrm{new}}\)-Brownian motion. Since 
    \(\E_Y[\mathcal{E}_t^{H,Y}|\mathcal{F}_0]=1\), the initial law remains unchanged. Observe that, under \(\mathbb{P}^{\mathrm{new}}_t\), the process \({Y}^N\) satisfies
    \[
    {Y}^N_{s\wedge \tau_H^Y}
    ={Y}_0^N
    +\int_0^{s\wedge \tau_H^Y}
    b^{N,h}({Y}^N_r)\,dr
    +\sqrt{2}\widetilde{{W}}^N_{s\wedge \tau_H^Y},
    \quad 0\leq s\leq t.
    \]
    Hence, it satisfies the same SDE as the original process \({X}^N\), stopped at its own exit from \(D_H\), with the same initial law. By the uniqueness of \({X}^N\) in law up to exit, the two stopped processes have the same distribution, yielding
    \begin{eqnarray*}
    \left|
    \int\varphi\,dP_t^H
    \right|
    &=&\left|
    \E_{\mathbb{P}^{\mathrm{new}}}[
    \varphi({Y}_t^N)\mathbbm{1}\{t<\tau_H^Y\}
    ]
    \right|
    =\left|
    \E_{\mathbb{P}^Y}[
    \mathcal{E}_t^{H,Y} \varphi({Y}_t^N)\mathbbm{1}\{t<\tau_H^Y\}
    ]
    \right|\\
    &\leq& 
    \sqrt{\E_{\mathbb{P}^Y}[(\mathcal{E}_t^{H,Y})^2]}
    \sqrt{\E_{\mathbb{P}^Y}[|\varphi({Y}_t^N)|^2\mathbbm{1}\{t<\tau_H^Y\}]}\\
    &\leq& \exp\left\{
    \frac{t}{4}\left(\sup_{D_H}|b^{N,h}|\right)^2
    \right\}
    \Vert p_0^{\otimes N}\Vert_{\infty}^{1/2}
    \Vert\varphi\Vert_{L^2(D_H)}
    \end{eqnarray*}
    for any \(\varphi\) Borel measurable.
    Choosing \(\varphi=\mathbbm{1}_F\) for a Lebesgue-null set \(F\subset D_H\), we conclude the absolute continuity of \(P^H\) with respect to the Lebesgue measure. Moreover, by the \(L^2\)-duality, the estimate above implies that \(\sup_{0\leq t\leq T}\|p_t^H\|_{L^2(D_H)}<\infty\).

    The rest of the statement can be proven by the Galerkin method based on sine projections. Namely, for 
    \(\mathbf j=(j_1,\ldots,j_{dN})\in\{1,2,\dots\}^{dN}\) 
    let 
    \[
    e_{\mathbf j}(x):=\frac{1}{H^{dN/2}}\prod_{\ell=1}^{dN}\sin\left(\frac{j_\ell\pi(x_\ell+H)}{2H}\right),
    \quad x\in\R^{dN},
    \]
    be the Dirichlet sine basis on \(L^2(D_H)\), and, enumerating them as \((e_j)_{j\ge1}\), define
    \[
    a_j(t)
    :=\int_{D_H}p_t^H(x)e_j(x)\,dx
    =\E[e_j({X}_t^N)\mathbbm{1}\{t<\tau_H^X\}]
    =\E[e_j({X}_{t\wedge\tau_H^X}^N)
    \mathbbm{1}\{{X}_0^N\in D_H\}],
    \]
    the last equality following from continuity of the particle paths and the vanishing of \(e_j\) on the boundary.
    Applying the It\^{o} formula to 
    \(e_j({X}_{t\wedge\tau_H^X}^N)\) and multiplying the result by 
    \(\mathbbm{1}\{{X}_0\in D_H\}\), 
    we then get
    \begin{multline*}
    e_j({X}_{t\wedge\tau_H^X}^N)
    \mathbbm{1}\{{X}_0^N\in D_H\}
    =e_j({X}_0^N)\mathbbm{1}\{{X}_0^N\in D_H\}
    +\int_0^t \mathbbm{1}\{s<\tau_H^X\}
    G_j({X}_s^N)\,ds\\
    +\sqrt{2}\int_0^t \mathbbm{1}\{s<\tau_H^X\}
    \nabla e_j({X}_s^N)\cdot d{W}_s,
    \end{multline*}
    where \(G_j({X}_s^N):=b^{N,h}({X}_s^N)\cdot\nabla e_j({X}_s^N)+\Delta e_j({X}_s^N)\).
    Taking expectations yields
    \[
    a_j(t)
=a_j(0)+\int_0^t\int_{D_H}G_j(x)p_s^H(x)\,dx\,ds,
    \]
    and, since 
    \(-\Delta e_{\mathbf j}
    =\lambda_{\mathbf j}e_{\mathbf j}\)
    with 
    \(\lambda_{\mathbf j}:=\left(\pi/(2H)\right)^2\sum_{\ell=1}^{dN}j_\ell^2\),
    enumerating \((\lambda_j)_{j\geq 1}\),
    \[
    a'_j(t)
    =-\lambda_j a_j(t)
    +\int_{D_H} b^{N,h}(x)p_t^H(x)\cdot \nabla e_j(x)\,dx
    \quad\text{a.e. } t,
    \quad a_j(0)=\int_{D_H} p_0^{\otimes N}(x)e_j(x)\,dx.
    \]
    Multiplying both sides by \(2a_j(t)\) and noting that
    \[
    2a_j(t)\langle b^{N,h}p_t^H,\,\nabla e_j\rangle
    =2\sqrt{\lambda_j}a_j(t)
    \left\langle b^{N,h}p_t^H,\,\frac{\nabla e_j}{\sqrt{\lambda_j}}\right\rangle
    \leq
    \lambda_j a_j^2(t)
    +\left|
    \left\langle
    b^{N,h}p_t^H,\,\frac{\nabla e_j}{\sqrt{\lambda_j}}
    \right\rangle
    \right|^2,
    \]
    we then get
    \begin{equation}\label{eq:e-j-aux}
        \frac{d}{dt}a_j^2(t)
        +\lambda_j a_j^2(t)
        \leq \left|
    \left\langle
    b^{N,h}p_t^H,\,\frac{\nabla e_j}{\sqrt{\lambda_j}}
    \right\rangle
    \right|^2.
    \end{equation}
    Define now 
    \(w(t):=\sum_{j=k+1}^\ell a_j(t)e_j\). By orthonormality of \(e_j\) and \(\nabla e_j/\sqrt{\lambda_j}\), it holds that 
    \[
    \Vert w(s)\Vert_2^2
    =\sum_{j=k+1}^\ell a_j^2(s)
    \quad\text{and}\quad
    \Vert\nabla w(s)\Vert_2^2
    =\sum_{j=k+1}^\ell \lambda_j a_j^2(s).
    \]
    We hence get from~\eqref{eq:e-j-aux}, integrating in time,
    \begin{equation}\label{eq:w-aux}
        \Vert w(t)\Vert_2^2
        +\int_0^t \Vert \nabla w(s)\Vert_2^2\,ds
        \leq \Vert w(0)\Vert_2^2
        +\int_0^t \sum_{j=k+1}^\ell 
        |\langle
        b^{N,h}p_s^H,\,\nabla e_j/\sqrt{\lambda_j}
        \rangle|^2\,ds.
    \end{equation}
    Since \(p_0^H\in L^2(D_H)\) and its sine coefficients are square-summable,
    \[
    \Vert w(0)\Vert_2^2
    =\sum_{j=k+1}^\ell |a_j(0)|^2
    \leq \sum_{j>k} |a_j(0)|^2
    \to 0,
    \]
    while by the Bessel's inequality 
    \[
    \sum_{j\geq 1} |\langle
        b^{N,h}p_t^H,\,\nabla e_j/\sqrt{\lambda_j}
        \rangle|^2
        \leq \Vert b^{N,h} p_t^H\Vert_2^2,
    \]
    the right-hand side being integrable on \([0,T]\) with any \(T>0\) fixed, yielding by dominated convergence that the integral to the right-hand side in~\eqref{eq:w-aux} tends to zero. Hence, it follows from \eqref{eq:w-aux} that \(\sup_{t\le T}\|w(t)\|_2^2\to0\) and \(\int_0^T\|\nabla w(s)\|_2^2\,ds\to0\), implying that the partial sums are Cauchy in both \(C([0,T],L^2(D_H))\) and \(L^2(0,T;H_0^{1}(D_H))\), the latter being due to the density of the sine span in \(H_0^{1}\). Since for any fixed \(t\) these are the \(L^2\)-Fourier projections of \(p_t^H\), their limit is \(p^H\), and in particular, \(p^H_t\) has zero trace for almost every \(t\). 
\end{proof}

\begin{lemma}\label{lem:chain-rule}
    For some \(\eta>0\) fixed and all \(r\geq 0\), define 
    \(\Phi_\eta(r):=(r+\eta)^q-\eta^q-q\eta^{q-1}r\). Denote 
    \(\phi_\eta=\Phi'_\eta\) and 
    \(f^H_t=dP^{N,H}_t/d\Pi_N\). It holds that
    \[
    \frac{d}{dt}\int_{D_H}\Phi_\eta(f^H)\,d\Pi_N
    =\langle \partial_t p^H,\, \phi_\eta(f^H)\rangle_{H^{-1}(D_H),\,H^1_0(D_H)}
    \]
    for a.e.\ \(t\), with the integral to the left-hand side being absolutely continuous in time. 
\end{lemma}
\begin{proof}
    The statement follows from the chain rule; the following argument is based on the version given in~\cite{KSV}. First note that,
    since by Lemma~\ref{lem:p-R-space}, it is known that 
    \(p^H\in L^2(0,T;H_0^{1}(D_H))\cap C([0,T],L^2(D_H))\),
    it also holds that \(p^H\in L^2(0,T;H^{-1}(D_H))\) by the embedding 
    \(L^2(D_H)\subset H^{-1}(D_H)\). 
    Furthermore, by the weak equation
    \[
    \Vert\partial_t p^H_t\Vert_{H^{-1}(D_H)}
    \leq \Vert \nabla p^H_t\Vert_2
    +\Vert b^{N,h}\Vert_{L^\infty(D_H)}
    \Vert p^H_t\Vert_2
    \]
    with the right-hand side square-integrable in time, which yields 
    \(\partial_t p^H\in L^2(0,T;H^{-1}(D_H))\) and therefore
    \(p^H\in H^1(0,T;H^{-1}(D_H))\).
    For a fixed \(\eta>0\), extend \(\phi_\eta\) to all \(\R\) by
    \[
    \phi_\eta(r)
    =\begin{cases}
        q\left(
        (r+\eta)^{q-1}-\eta^{q-1}
        \right),& r\geq 0,\\
        q(q-1)\eta^{q-2} r,&
        r<0;
    \end{cases}
    \]
    the values and derivatives match at zero. Thus \(\phi_\eta\in C^1(\R)\),
    \(\phi_\eta(0)=0\) and 
    \(|\phi'_\eta|\leq q(q-1)\eta^{q-2}\). 
    Set also \(\Phi_\eta(r)=\int_0^r \phi_\eta(u)\,du\) 
    and 
    \(G_\eta(x,z)
    =p_\pi(x)\Phi_\eta(z/p_\pi(x))\), where \(p_\pi=\pi^{\otimes N}\) is the density of \(\Pi_N\);
    note that \(c_{\pi,H}
    :=\min_{\overline{D}_H} p_\pi>0\)
    and \(p_\pi, 1/p_\pi\in W^{1,\infty}(D_H)\). The function \(G_\eta\) is measurable in \(x\) and \(C^1\) in \(z\), 
    with \(\partial_z G_\eta(x,z)=\phi_\eta(z/p_\pi(x))\). 
    Since for the operator 
    \(T_\eta(v)(x):=\phi_\eta(v(x)/p_\pi(x))\) it holds that 
    \(\Vert T_\eta(v)\Vert_2\leq 
    q(q-1)\eta^{q-2}\Vert v\Vert_2/c_{\pi,H}\), it is bounded from \(L^2(D_H)\) into itself. Given that for any \(v\in H_0^1(D_H)\),
    \[
    \Vert\nabla T_\eta(v)\Vert_2
    =\left\Vert
    \phi'_\eta(v/p_\pi)
    \left(
    \frac{\nabla v}{p_\pi}
    -\frac{v\nabla p_\pi}{p_\pi^2}
    \right)
    \right\Vert_2
    \leq q(q-1)\eta^{q-2}\left(
    \frac{\Vert \nabla v\Vert_2}{c_{\pi,H}}
    +\frac{\Vert v\Vert_2 \Vert \nabla p_\pi\Vert_\infty }{c_{\pi,H}^2}
    \right),
    \]
    and its trace is zero because \(v/p_\pi\) has zero trace and \(\phi_\eta(0)=0\), the operator is bounded from \(H_0^1(D_H)\) into itself as well. Lemma A.2 in~\cite{KSV} then yields the claim.
\end{proof}

\begin{lemma}\label{lem:Z-R-deriv}
    Let \(Z_H(t):=\int_{D_H} (f_t^H(x))^q\,d\Pi_N(x)\). For \(H>0\) large enough and any \(0\leq t\leq T\), it holds that 
    \(Z_H\geq C_{H,T}>0\), is absolutely continuous and satisfies
    \begin{equation}\label{eq:Z-R-derivative}
    Z'_H(t)
    =q(q-1)\int_{\{f^H_t>0\}} 
    \left(
    -(f^H_t)^{q-2}|\nabla f^H_t|^2
    +(f_t^H)^{q-1}u\cdot \nabla f^H_t
    \right)\,d\Pi_N
    \quad \text{a.e. } t,
    \end{equation}
    where \(u_i(x)=b_i^{N,h}(x)-b_i^\pi(x_i)\),
    \(i=1,\dots,N\), and \(f_t^H\) is defined in Lemma~\ref{lem:chain-rule}.
\end{lemma}
\begin{proof}
First note that, since by Theorem~\ref{th:stationary-converse-paper} the density \(p_\pi\) is strictly positive and by Lemma~\ref{le:Taylor} it is \(C^1\) on \(D_H\), the function \(f^H\) belongs to the same spaces as those given in Lemma~\ref{lem:p-R-space} and the proof of~\ref{lem:chain-rule}.
    Observing that 
    \(\nabla p_t^H-b^{N,h}p_t^H
    =p_\pi(\nabla f_t^H-u f_t^H)\),
    we then get by Lemma~\ref{lem:chain-rule}
    \begin{eqnarray}\label{eq:dPhi-aux}
        \frac{d}{dt}\int_{D_H}
        \Phi_\eta(f_t^H)\,d\Pi_N 
        &=&-\int_{D_H}\left(
        \nabla p_t^H-b^{N,h}p_t^H
        \right)
        \cdot\nabla \phi_\eta(f^H)
        \,dx \nonumber \\
        &=&
        -\int_{D_H}\left(
        \nabla f_t^H-uf_t^H
        \right)
        \cdot\nabla \phi_\eta(f_t^H)
        \,d\Pi_N \nonumber \\
        &=& q(q-1)\int_{D_H}
        (f_t^H+\eta)^{q-2}\left(
        -|\nabla f_t^H|^2
        +f_t^H u\cdot \nabla f_t^H
        \right)\,d\Pi_N,
    \end{eqnarray}
    and, integrating both sides in time, come to
    \begin{multline}\label{eq:Phi-aux}
        \int_{D_H}\left(
        \Phi_\eta(f_t^H)-\Phi_\eta(f_0^H)
        \right)\,d\Pi_N\\
        =q(q-1)\int_0^t 
        \int_{D_H}
        (f_s^H+\eta)^{q-2}\left(
        -|\nabla f_s^H|^2
        +f_s^H u\cdot \nabla f_s^H
        \right)\,d\Pi_N\,ds.
    \end{multline}
    Our aim is to show that, as \(\eta\to 0\), the expression~\eqref{eq:Phi-aux} converges to 
    \begin{equation}\label{eq:Z-R-aux}
    Z_H(t)-Z_H(0)
    =q(q-1)\int_0^t 
        \int_{\{f_s^H>0\}}
        (f_s^H)^{q-2}\left(
        -|\nabla f_s^H|^2
        +f_s^H u\cdot \nabla f_s^H
        \right)\,d\Pi_N\,ds,
    \end{equation}
    which by the fundamental theorem of calculus would give~\eqref{eq:Z-R-derivative} alongside its absolute continuity.

    For the left-hand side, note that \(\Phi_\eta(r)\to r^q\) as \(\eta\to 0\), and, since for any \(r\geq 0\),
    \[
    0\leq \Phi'_\eta(r)
    =q(q-1)\int_0^r (u+\eta)^{q-2}\,du
    \leq qr^{q-1}
    \]
    and \(\Phi_\eta(0)=\phi_\eta(0)=0\), it holds that \(0\leq\Phi_\eta(r)\leq r^q\). Since \((f_t^H)^q\) and \((f_0^H)^q\) are integrable, the left-hand side in~\eqref{eq:Phi-aux} tends to \(Z_H(t)-Z_H(0)\) by dominated convergence.

    For the first summand in the right-hand side of~\eqref{eq:Phi-aux} we have, by Young's inequality and since \(q<2\), 
    \begin{multline}\label{eq:dPhi-aux2}
    (f^H_t+\eta)^{q-2}\left(
        -|\nabla f_t^H|^2
        +f_t^H u\cdot \nabla f_t^H
        \right)
        \leq \frac{(f^H+\eta)^{q-2}}{2}\left(
        -|\nabla f^H|^2
        +|u|^2(f^H)^2
        \right) \\
        \leq -\frac{1}{2}(f_t^H+\eta)^{q-2}
        |\nabla f_t^H|^2
        +\frac{1}{2}|u|^2(f_t^H)^q,
    \end{multline}
    provided \(f_t^H>0\); if \(f_t^H=0\), both products are zero. Integrating~\eqref{eq:dPhi-aux} in time and using~\eqref{eq:dPhi-aux2} alongside the bound on \(\Phi_\eta\), we then get
    \begin{multline*}
    \int_{D_H} \Phi_\eta(f_t^H)\,d\Pi_N
    +\frac{q(q-1)}{2}
    \int_0^t\int_{D_H}
    (f_s^H+\eta)^{q-2}|\nabla f_s^H|^2
    \,d\Pi_N\,ds\\
    \leq \int_{D_H}(f_0^H)^q\,d\Pi_N
    +\frac{q(q-1)}{2}
    \Vert u\Vert_{D_H,\infty}^2
    \int_0^t\int_{D_H}
    (f_s^H)^q\,d\Pi_N\,ds,
    \end{multline*}
    which, since \(\Phi_\eta(f_t^H)\geq 0\) for any \(t\geq 0\), yields
    \begin{multline}\label{eq:Z-r-t1}
        \int_0^t\int_{D_H}
        (f_s^H+\eta)^{q-2}
        |\nabla f_s^H|^2\,d\Pi_N\,ds
        \leq \frac{2}{q(q-1)}
        \int_{D_H}
        (f_0^H)^q\,d\Pi_N\\
        +\Vert u\Vert_{D_H,\infty}^2
        \int_0^t\int_{D_H}
        (f_s^H)^q\,d\Pi_N\,ds,
    \end{multline}
    the right-hand side being finite and independent of \(\eta\). Since the integrand to the left-hand side decreases in \(\eta\), its limit on \(\{f_s^H>0\}\) is \((f_s^H)^{q-2}|\nabla f_s^H|^2\); on \(\{f_s^H=0\}\) it is zero due to the vanishing gradient. Hence, by monotone convergence the first summand in the right-hand side of~\eqref{eq:Phi-aux} converges to the respective term in~\eqref{eq:Z-R-aux}, the latter quantity being finite by~\eqref{eq:Z-r-t1}. 

    For the remaining term in~\eqref{eq:Phi-aux} we note that, on \(\{f_s^H>0\}\), it holds 
    \[
    |(f_s^H+\eta)^{q-2}f_s^H u
    \cdot \nabla f_s^H|
    \leq \Vert u\Vert_{D_H, \infty} (f_s^H)^{q-1} 
    |\nabla f_s^H|,
    \]
    with the majorant being integrable due to
    \begin{multline*}
        \int_0^t\int_{\{f_s^H>0\}}
        (f_s^H)^{q-1}|\nabla f_s^H|
        \,d\Pi_N\,ds
        \leq \left(
        \int_0^t \int_{D_H}
        (f_s^H)^q \,d\Pi_N\,ds
        \right)^{1/2}\\
        \times \left(
        \int_0^t \int_{\{f_s^H>0\}}
        (f_s^H)^{q-2}|\nabla f_s^H|^2
        \,d\Pi_N\,ds
        \right)^{1/2}.
    \end{multline*}
    Dominated convergence yields the required limit.

    Lastly, let \({Y}\) and \(\mathcal{E}\) be defined as in the proof of Lemma~\ref{lem:p-R-space}, and denote \(m_H^X(t):=
    \mathbb{P}(\tau_H^X>t)\).
    Choosing \(H>0\) large enough so that the initial mass inside \(D_H\) is positive, one has, by Jensen's inequality, 
    \begin{multline*}
    Z_H(t) 
    =\int_{D_H} (f_t^H)^q\,d\Pi_N
    \geq \left(
    \int_{D_H} f_t^H\,d\Pi_N
    \right)^q
    =(m_H^X(t))^q
    \geq (m_H^X(T))^q\\
    =(\E_Y[\mathcal{E}_T
    \mathbbm{1}\{\tau_H^Y>T\}])^q
    =:C_{H,T}>0,
    \end{multline*}
    since for any interior starting point, \({Y}\) has a positive probability of staying inside \(D_H\) until \(T\).
\end{proof}

\begin{lemma}\label{lem:KL-comparison}
    Let \(d\nu^H_t:=((f_t^H)^q/Z_H(t))\,d\Pi_N\). For a.e.\ \(t\) it holds that
    \begin{equation}\label{eq:Dq-KL}
    D_q(P_t^{N,H}\Vert \Pi_N)
    \leq \KL(\nu^H_t\Vert\Pi_N)
    \leq \frac{C_\pi q^2}{4}
    \int_{\{f_t^H>0\}} 
    |\nabla \log f_t^H|^2\,d\nu_t^H,
    \end{equation}
    where \(C_\pi\) is the LSI constant given in Theorem~\ref{th:LSI}.
\end{lemma}
\begin{proof}
We start with showing the second inequality. First, for \(\eta>0\), define an auxiliary function 
\(g_t^\eta:=(f_t^H+\eta)^{q/2}-\eta^{q/2}\);
it satisfies \(g^\eta \in L^2(0,T;H_0^1(D_H))\) and
\(\nabla g^\eta_t
=(q/2)(f_t^H+\eta)^{(q-2)/2}
\nabla f_t^H\). Since \(q/2\leq 1\), by concavity \(0\leq g^\eta_t\leq (f_t^H)^{q/2}\), and \(g^\eta_t\to (f_t^H)^{q/2}\) pointwise. Hence, \(|g^\eta_t-(f_t^H)^{q/2}|^2
\leq (f_t^H)^q\), the right-hand side being integrable in time and space, yielding the corresponding convergence in \(L^2\). For the gradient, one can define \(G_t:=(q/2)(f_t^H)^{(q-2)/2}\nabla f_t^H\) on \(\{f_t^H>0\}\) and \(G_t=0\) on \(\{f_t^H=0\}\); by~\eqref{eq:Z-r-t1}, it is square-integrable in time and space. Since \(\nabla g^\eta_t\to G_t\) a.e.\ and 
\(|\nabla g_t^\eta-G_t|^2\leq |G_t|^2\), the gradients converge in \(L^2\) by dominated convergence. Hence, \((f^H)^{q/2}\) has a square-integrable weak gradient and a zero trace.  

Extending \((f^H)^{q/2}\) by zero outside \(D_H\), we then get, by Theorem~\ref{th:LSI} and since by tensorisation 
\(\pi^{\otimes N}\) satisfies the logarithmic Sobolev inequality with the same constant \(C_\pi\),
    \begin{multline*}
    \Ent_{\Pi_N}((f_t^H)^q)
    =\int_{\R^{dN}} (f_t^H)^q\log\left(
    \frac{(f_t^H)^q}{Z_H}
    \right)\,d\Pi_N
    =Z_H\int_{\R^{dN}}
    \log\left(
    \frac{d\nu_t^H}{d\Pi_N}
    \right)\,d\nu_t^H\\
    =Z_H\KL(\nu_t^H\Vert\Pi_N)
    \leq C_\pi 
    \int_{\R^{dN}} |\nabla ((f_t^H)^{q/2})|^2
    \,d\Pi_N,
    \end{multline*}
    where
    \[
    \int_{\R^{dN}} |\nabla ((f_t^H)^{q/2})|^2
    \,d\Pi_N
    =\frac{q^2}{4}\int_{\{f_t^H>0\}}
    (f_t^H)^q |\nabla \log f_t^H|^2\,d\Pi_N
    =\frac{q^2}{4}Z_H 
    \int_{\{f_t^H>0\}}|\nabla \log f_t^H|^2
    \,d\nu_t^H.
    \]
    Since the weak gradient vanishes a.e.\ on \(\{f_t^H=0\}\), that set contributes zero to the gradient integral. Dividing by \(Z_H(t)\), which is strictly positive by Lemma~\ref{lem:Z-R-deriv}, proves the second inequality in~\eqref{eq:Dq-KL}.

    For the remaining inequality, denoting by 
    \(m_H^X(t)=P_t^{N,H}(D_H)\in(0,1]\) the mass of the killed law,
    one observes that, since \(\nu_t^H\) integrates to one,
    \begin{eqnarray*}
        \KL(\nu_t^H\Vert\Pi_N)
        -D_q(P_t^{N,H}\Vert\Pi_N)
        &=&\int_{\{f_t^H>0\}}
        \log\left(
        \frac{d\nu_t^H}{d\Pi_N}
        \right)\,d\nu_t^H
        -\frac{1}{q-1}\log Z_H(t)\\
        &=&\frac{q}{q-1}\left(
        (q-1)\int_{\{f_t^H>0\}}
        \log f_t^H\,d\nu_t^H
        -\log Z_H(t)
        \right)\\
        &=&\frac{q}{q-1}\left(
        \KL(\nu_t^H\Vert P_t^{N,H}/m_H^X(t))
        -\log m_H^X(t)
        \right)
        \geq 0.
    \end{eqnarray*}
    The set \(\{f_t^H=0\}\) has zero measure under both \(\nu_t^H\) and \(P_t^{N,H}/m_H^X(t)\).
\end{proof}

\end{document}